\documentclass[12pt]{amsart}
\usepackage{graphicx}
\usepackage{tikz}
\usepackage{pgfplots}
\usepackage{amscd}
\usepackage{amsfonts}
\usepackage{bbm}
\usepackage{times}
\usepackage{amssymb}
\usepackage{mathrsfs}
\usepackage{tabularx}
\usepackage{amsthm}
\usepackage{amsmath}
\usepackage{hyperref}

\numberwithin{equation}{section}

\newtheorem*{proof of theorem 1.1}{Proof of Theorem 1.1}
\newtheorem*{proof of theorem 1.3}{Proof of Theorem 1.3}
\newtheorem*{proof of theorem 1.2}{Proof of Theorem 1.2}
\newtheorem*{proof of theorem 1.4}{Proof of Theorem 1.4}
\newtheorem*{theorema}{Theorem A}
\newtheorem*{theoremb}{Theorem B}
\newtheorem*{theoremc}{Theorem C}
\newtheorem{theoremd}{Theorem}

\newtheorem{theorem}{Theorem}[section]
\newtheorem{proposition}{Proposition}[section]
\newtheorem{corollary}{Corollary}[section]

\newtheorem{remark}{Remark}[section]
\newtheorem{lemma}{Lemma}[section]

\numberwithin{equation}{section}

\def\Q{\mathcal Q}
\def\D{\mathbb D}

\def\qp{\Q_p}
\def\qp0{\Q_{p,0}}
\def\qk{\mathcal{Q}_K}
\def\qk0{\mathcal{Q}_{K,0}}

\begin{document}
\title[  ]{Embedding theorems for weighted Hardy spaces and their applications}
\author{Hasi Wulan and Wenchao Xu}

\address{Hasi Wulan\\ Department of Mathematics, Shantou University \\Shantou 515063, People's Republic of China.}
\email{wulan@stu.edu.cn }
\address{Wenchao Xu\\ Department of Mathematics, Shantou University \\Shantou 515063, People's Republic of China }
\email{17wcxu@stu.edu.cn}

\begin{abstract}  For the Muckenhoupt weight $\omega\in A_p, 1<p<\infty$, we prove the sharp estimate for the norm of the Poisson operator
\[
\|P[f]\|_{L^p(\mu)}
\leq C(p)\,\|\mu\|_{\operatorname{Car}(\omega)}^{1/p}
[\omega]_{A_p}^{1/(p-1)}
\|f\|_{L^p_\omega(\mathbb T)}
\]
if \(\mu\) is \((\omega,1)\)-Carleson measure, and show that the exponent \(1/(p-1)\) cannot be improved. For the weighted Hardy spaces \(H_{\omega}^{p}(\mathbb{D})\) with $\omega\in A_p$, we build corresponding Carleson’s embedding theorems from $H_{\omega}^{p}(\mathbb{D})$ to $L^q(\mu)$ for all \(1<p,q<\infty\). As applications, we give complete boundedness and compactness characterizations for the Volterra-type operator between weighted Hardy spaces by introducing the weighted Lipschitz spaces \(\Lambda^{\alpha}_{\omega}\) and \(\lambda^{\alpha}_{\omega}\).

\vskip 3mm \noindent
		
\end{abstract}

	

\footnotetext[1]
{This research is supported by the National Natural Science Foundation of China (Grant Number 12371131)}
	
\maketitle
\section{Introduction}
\vskip 8mm
	
The Carleson embedding theorem \cite{Ca62} in terms of Poisson integrals characterizes the conditions for a nonnegative Borel measure \(\mu\) on the unit disc \(\D\) under which the Poisson extension from $L^p(\mathbb{T})$ on the unit circle $\mathbb{T}$ into $L^p(\D,\mu)$ is bounded. 

\begin{theorema}[Carleson]\label{thma}
Let \(1<p<\infty\) and let \(\mu\) be a non-negative  Borel measure on \(\mathbb{D}\).
Then the inequality
\[
\|P[f]\|_{L^p(\mu)}\leq C\|f\|_{L^p(\mathbb{T})}
\]
holds for all functions $f\in L^p(\mathbb{T})$ if and only if \(\mu\) is \(1\)-Carleson measure. Here, \(P[f]\) denotes the Poisson integral of \(f\).
\end{theorema}

Duren \cite{Du69} extended Carleson’s embedding theorem for the Hardy space \(H^p(\mathbb{D})\) as follows. 

\begin{theoremb}[Carleson-Duren]\label{thmb}
Let \(0<p\leq q<\infty\) and let \(\mu\) be a non-negative Borel measure on \(\mathbb{D}\).
Then the inequality
\[
\|f\|_{L^q(\mu)}\leq C\|f\|_{H^p(\mathbb{D})}
\]
holds for all functions $f\in H^p(\D)$ if and only if \(\mu\) is \((q/p)\)-Carleson measure.
\end{theoremb}

For the range \(0<q<p<\infty\), Luecking \cite{Lu85} and Videnskii \cite{Vi88} independently introduced the sweep function
\[
S_{\mu}(\zeta)=\frac{1}{2\pi}\int_{\mathbb{D}}\frac{1-|z|^2}{|\zeta-z|^2}\,d\mu(z),
\]
and established the following result.
\begin{theoremc}[Luecking-Videnskii]\label{thmc}
Let \(0<q<p<\infty\) and let \(\mu\) be a non-negative Borel measure on \(\mathbb{D}\).
Then the inequality
\[
\|f\|_{L^q(\mu)}\leq C\|f\|_{H^p(\mathbb{D})}
\]
holds for all functions $f\in H^p(\D)$ if and only if \(S_{\mu}\) belongs to \(L^{p/(p-q)}(\mathbb{T})\).
\end{theoremc}


A positive function $\omega$ on $\mathbb{T}$ is said to be a weight if $\omega\in L^1(\mathbb{T})$. Let \(S(I)\) denote the Carleson square associated to an arc \(I\subset\mathbb{T}\), defined by 
\[
S(I)=\{r\zeta\in \mathbb{D}:1-m(I)\leq r<1,\ \zeta\in I\},
\]
where \(m(I)=\int_I dm(\zeta)\) is normalized length of \(I\). 
For a weight \(\omega\), a non-negative Borel measure \(\mu\) on \(\mathbb{D}\) and $0<s<\infty$, we say that \(\mu\) is \((\omega,s)\)-Carleson measure if
\[
\|\mu\|_{\mathrm{Car}(\omega,s)}:=\sup_{I\subset\mathbb{T}}\frac{\mu(S(I))}{\omega(I)^s}<\infty,
\]
where \(\omega(I)=\int_I\omega(\zeta)\,dm(\zeta)\). If \(\omega\equiv1\), this reduces to the classical \(s\)-Carleson measure. 

For \(0<p<\infty\) and a weight \(\omega\), the weighted Lebesgue space \(L_{\omega}^p(\mathbb{T})\) consists of all complex-valued measurable functions \(f\) on \(\mathbb{T}\) such that
\[
\|f\|_{L^p_{\omega}(\mathbb{T})}:=\left(\int_{\mathbb{T}}|f(\zeta)|^p\omega(\zeta)\,dm(\zeta)\right)^{1/p}<\infty;
\]
the weighted Hardy space \(H_{\omega}^{p}(\mathbb{D})\) consists of all analytic functions \(f\) on \(\mathbb{D}\) satisfying
\[
\|f\|_{H_{\omega}^p(\mathbb{D})}:=\sup_{0<r<1}\left(\int_{\mathbb{T}}|f(r\zeta)|^p\omega(\zeta)\,dm(\zeta)\right)^{1/p}<\infty.
\]
When \(\omega\equiv1\), this reduces to the classical Hardy space \(H^p(\mathbb{D})\). For the classical theory of Hardy spaces, we refer to \cite{Du70,Ko98,Pa14}. 

It is known that the boundedness of some operators \(T: L_{\omega}^{p}(\mathbb{T})\to L_{\omega}^{p}(\mathbb{T})\), such as the Hardy-Littlewood maximal operator, the Hilbert transform and the Calderón--Zygmund operator, depends on the so-called \(A_p\) weights. See, for example, the works of Muckenhoupt as well as Coifman, Fefferman, Hunt and Wheeden \cite{CF74,GCRF85,Mu72}. For this kind of operators $T$, a natural question is to seek optimal quantitative bounds of \(\|T\|_{L_{\omega}^{p}(\mathbb{T})\rightarrow L_{\omega}^{p}(\mathbb{T})}\). Due to its connections with sharp regularity results for solutions of the Beltrami equation, there has been considerable interest in finding such precise dependence for more singular operators after the works of Astala, Iwaniec, and Saksman \cite{AIS01}. 

For \(1<p<\infty\), a weight $\omega$ is called \(A_p\) weight, denoted by $\omega\in A_p$, if
\[
[\omega]_{A_p}:=\sup_I\left(\frac{1}{m(I)}\int_I\omega\,dm\right)
\left(\frac{1}{m(I)}\int_I\omega^{1-p^{\prime}}\,dm\right)^{p-1}<\infty,
\]
where the supremum is taken over all arcs \(I\subset\mathbb T\).

For the Hardy-Littlewood maximal operator $M$ on $L_{\omega}^{p}(\mathbb{T})$ with \(\omega\in A_p\), Buckley \cite{Bu93} gave the following estimate:
\begin{equation}\label{eq:1}
\|M\|_{L_{\omega}^{p}(\mathbb{T})\rightarrow L_{\omega}^{p}(\mathbb{T})}\leq C[\omega]_{A_p}^{1/(p-1)}, \qquad 1<p<\infty.
\end{equation}
The operator norm estimates for the Beurling-Ahlfors transform, the Hilbert transform, and the Riesz transforms on  \(L_{\omega}^2(\mathbb{T})\), see \cite{PV02}, \cite{Pe07} and \cite{Pe08}.


\vskip 2mm
In this paper, we consider the weighted Hardy spaces \(H_{\omega}^{p}(\mathbb{D})\) with the Muckenhoupt weights $\omega\in A_p$, and build correspending Carleson’s embedding theorem from $H_{\omega}^{p}(\mathbb{D})$ to $L^q(\mu)$. As applications, we give complete boundedness and compactness characterizations for the Volterra-type operator between weighted Hardy spaces by introducing the weighted Lipschitz spaces \(\Lambda^{\alpha}_{\omega}\) and the little weighted Lipschitz space \(\lambda^{\alpha}_{\omega}\).
\vskip 2mm

We first give a sharp quantitative estimate for the norm of the Poisson extension operator $P$ in terms of \([\omega]_{A_p}\) under the assumption that \(\mu\) is \((\omega,1)\)-Carleson measure.

\begin{theorem}\label{thm:1.1}
Let \(1<p<\infty\), \(\omega\in A_p\), and let \(\mu\) be \((\omega,1)\)-Carleson measure on \(\mathbb D\). Then the Poisson extension operator \(P\) satisfies
\[
\|P\|_{L^p_\omega(\mathbb T)\to L^p(\mu)}\le C\,\|\mu\|_{\operatorname{Car}(\omega,1)}^{1/p}[\omega]_{A_p}^{1/(p-1)},
\]
where the constant \(C\) depends only on \(p\). Moreover, the exponent $\frac{1}{p-1}$ is optimal.
\end{theorem}

One of our main results in this paper can be stated as follows. 
\begin{theorem}\label{thm:1.2}
Let \(1<p,q<\infty\), let \(\mu\) be a positive Borel measure on \(\mathbb{D}\) and \(\omega\in A_p\). Then the following assertions hold.

\text{Case I}: \(1<p\leqslant q<\infty\).
\begin{enumerate}
\item[(i)] The identity embedding \(I_d:H_{\omega}^{p}(\mathbb{D})\to L^q(\mu)\) is bounded if and only if 
\[
\sup_{I\subset\mathbb{T}}\frac{\mu(S(I))}{\omega(I)^{q/p}}<\infty.
\]
\item[(ii)] The identity embedding \(I_d:H_{\omega}^{p}(\mathbb{D})\to L^q(\mu)\) is compact if and only if
\[
\lim_{|I|\to0}\frac{\mu(S(I))}{\omega(I)^{q/p}}=0.
\]
\end{enumerate}

\text{Case II}: \(1<q<p<\infty\). The following conditions are equivalent:
\begin{enumerate}
\item[(i)] The identity embedding \(I_d:H_{\omega}^{p}(\mathbb{D})\to L^q(\mu)\) is compact.
\item[(ii)] The identity embedding \(I_d:H_{\omega}^{p}(\mathbb{D})\to L^q(\mu)\) is bounded.
\item[(iii)] The function
\[
\Phi_{\mu,\omega}(\zeta)=\int_{\Gamma(\zeta)}\frac{d\mu(z)}{\omega(I_z)}
\]
belongs to \(L^{p/(p-q)}(\omega)\), where \(\Gamma(\zeta)\) is the admissible approach region.
\item[(iv)] The function
\[
\Psi_{\mu,\omega}(\zeta)=\int_{\mathbb{D}}
\left(\frac{1-|z|}{|1-\overline{\zeta}z|}\right)^\lambda
\frac{d\mu(z)}{\omega(I_z)}
\]
belongs to \(L^{p/(p-q)}(\omega)\) for all sufficiently large \(\lambda>p\).
\end{enumerate}
\end{theorem}

\begin{remark} 
The authors of \cite{SLL23} studied the boundedness of this embedding. For \(p\le q\), we give an alternative proof of the boundedness criterion and characterize compactness. For \(q<p\), we give a criterion in terms of \(\Phi_{\mu,\omega}\) and show that boundedness implies compactness.
\end{remark}

Throughout the paper, for two real-valued functions \(E_1,E_2\), we write \(E_1\asymp E_2\) (respectively, \(E_1\lesssim E_2\)) if there exists a positive constant \(C\), independent of $E_1$ and $E_2$, such that \((1/C)E_1\le E_2\le CE_1,\) (respectively, \(E_1\le CE_2\)).

\vskip 8mm
	\section{Some lemmas}
\vskip 8mm

\subsection{Muckenhoupt weights}

We first recall some basic properties of \(A_{p}\) weights.
\begin{lemma}[\cite{Ga81}]\label{lem:2.1}
Let \(1<p<\infty\) and  \(\omega\in A_p\). Then the following assertions hold:
\begin{enumerate}
\item If \(\omega\in A_p\), then \(\omega\in A_q\) for any \(q\geq p\). In fact, \([\omega]_{A_q}\le [\omega]_{A_p}\).
\item \(\omega\in A_p\) if and only if \(\omega^{1-p'}\in A_{p'}\) and moreover \([\omega^{1-p'}]_{A_{p'}}=[\omega]_{A_p}^{1/(p-1)}.\)
\item There exists \(0<\epsilon<p-1\) such that
\(
\omega\in A_{p-\epsilon}.
\)
\end{enumerate}
\end{lemma}

\begin{lemma}[\cite{HP13}]\label{lem:2.2}
Let \(1<p<\infty\) and  \(\omega\in A_p\). Then there exists \(\gamma>0\) such that, for every arc \(I\subset\mathbb T\),
\[
\left(\frac{1}{m(I)}\int_I \omega^{1+\gamma}\,dm\right)^{1/(1+\gamma)}\le\frac{2}{m(I)}\int_I \omega\,dm.
\]

\end{lemma}

\begin{lemma}[\cite{Ga81}]\label{lem:2.3}
 Let \(1 < p < \infty\) and \(\omega\in A_p\). Then there exists \(\gamma>0\) such that for any arcs \(I \subset J\subset\mathbb{T}\), 
\[
\frac{1}{2}\left( \frac{m(J)}{m(I)} \right)^{\frac{\gamma}{1+\gamma}}\leq\frac{\omega(J)}{\omega(I)} \leq [\omega]_{A_p} \left( \frac{m(J)}{m(I)} \right)^p.
\]
\end{lemma}



\subsection{Weighted Hardy spaces and Maximal functions}
Let \(1<p<\infty\) and \(\omega\in A_p\). If \(f\in H_\omega^p(\mathbb D)\), then the radial limit \(f(\zeta)\) exists for almost every \(\zeta\in\mathbb T\), and \(f=P[f]\). Moreover,
\[
\|f\|_{L_\omega^p(\mathbb T)}\leq \|f\|_{H_\omega^p(\mathbb D)}\lesssim \|f\|_{L_\omega^p(\mathbb T)},
\]
The  result can be found in \cite{SW73}. Note that each of the following spaces is dense in \(H_{\omega}^{p}(\mathbb{D})\): \(H^{\infty}\), the space of functions analytic on the closed unit disk, and the space of all polynomials.
For \(\zeta\in \mathbb{T}\) and \(\sigma>1\) the admissible approach region \(\Gamma_{\sigma}(\zeta)\) is defined as
\[\Gamma(\zeta)=\Gamma_{\sigma}(\zeta)=\{z\in\mathbb{D}:|z-\zeta|<\sigma(1-|z|)\}.\]
The admissible approach region \(\Gamma_{\sigma}(\zeta)\) is comparable to a sector with aperture determined by \(\sigma\), symmetric about the radius \([0,\zeta]\). 
If \(E_{z}=\{\zeta\in\mathbb{T}:z\in\Gamma(\zeta)\}\), then 
\begin{equation}\label{eq:4}
m(E_{z})=\int_{\mathbb{T}}\chi_{\Gamma(\zeta)}(z)dm(\zeta)\asymp 1-|z|.
\end{equation}
For any function \(f(z)\) on the disk, define the nontangential maximal function of \(f\) by
\[
Nf(\zeta)=N_{\sigma}f(\zeta)=\sup_{z\in\Gamma_{\sigma}(\zeta)}|f(z)|,
\]
and the radial maximal function of \(f\) is defined on \(\mathbb{T}\) by
\[
M_{rad}f(\zeta)=\sup_{0\leq r<1}|f(r\zeta)|.
\]
\begin{remark} The non-tangential maximal function
\(N_{\sigma} f: \mathbb{T}\rightarrow[0,\infty]\)is lower semicontinuous on \(\mathbb T\). 
Indeed, if \(\lambda\in\mathbb R\) and \(\zeta\in\mathbb T\) are such that \(N_\sigma f(\zeta)>\lambda,\) then there exists \(z\in\Gamma_\sigma(\zeta)\) such that \(|f(z)|>\lambda.\)
Since
\[
z\in\Gamma_\sigma(\zeta')\quad\text{for all } \zeta'\in\mathbb T\text{ with }|\zeta-\zeta'|<\sigma(1-|z|)-|z-\zeta|,
\]
we see that \(N_\sigma f(\zeta')>\lambda\) for all \(\zeta'\) in a relatively open neighbourhood of \(\zeta\) in \(\mathbb T\).
\end{remark} 
The  Hardy-Littlewood maximal function of \(f\in L^{1}(\mathbb T)\) is defined by
\[
 Mf(\zeta):= \sup_{I} \frac{1}{m(I)} \int_I |f(\eta)|\,dm(\eta), \qquad \zeta\in\mathbb T,
\]
where the supremum is taken over all arcs \(I\subset\mathbb T\) containing \(\zeta\).

\begin{remark}
 Let \(f\in L^{1}(\mathbb T)\). It follows from \cite[Lemma~2.2]{GM05} that there exists a constant
\(C>0\) such that
\begin{equation}\label{eq:5}
N(P[f])(\zeta)\le C\,Mf(\zeta),\qquad \zeta\in\mathbb T.
\end{equation}
Consequently, for \(1<p<\infty\) and \(\omega\in A_p\), 
we obtain
\begin{equation}\label{eq:6}
\|N f\|_{L_\omega^p(\mathbb T)}\lesssim[\omega]_{A_p}^{1/(p-1)}\|f\|_{H_{\omega}^{p}(\mathbb{D})},\qquad f\in H_{\omega}^{p}(\mathbb{D}).
\end{equation}
\end{remark} 


\subsection{Hardy--Stein type and Littlewood--Paley type  estimates}
For \(f\in H(\mathbb D)\), define the Lusin area function by
\[
S_f(\zeta)=\left(\int_{\Gamma_\sigma(\zeta)}|f'(z)|^2\,dA(z)\right)^{1/2},\qquad \zeta\in \mathbb{T}.
\]
The weighted Fefferman--Stein estimate states that(see \cite{SW73,GW74}), for
\(1<p<\infty\), \(\omega\in A_p\), 
\begin{equation}\label{eq:7}
\|f\|_{H_\omega^p(\mathbb{D})}^p\asymp|f(0)|^p+\int_{\mathbb T}S_f^p(\zeta)\omega(\zeta)\,dm(\zeta).
\end{equation}

We say that a weight \(\omega\) belongs to the class \(A_\infty\) if
\[
[\omega]_{A_\infty}:=\sup_{I}\left(\frac1{m(I)}\int_I \omega\,dm\right)\exp\left(\frac1{m(I)}\int_I \log\omega^{-1}\,dm\right)<\infty,
\]
where the supremum is taken over all arcs \(I\subset\mathbb T\).
We shall  use the classical Bloch space \(\mathcal B\), which consists of all \(g\in H(\mathbb{D})\)  for which
\[
\sup_{z\in\mathbb D}(1-|z|^{2})|g'(z)|<\infty.
\]
Let \(\omega\) be a positive integrable weight on \(\mathbb T\) such that \(\log\omega\in L^1(\mathbb T)\). Define the outer function
\begin{equation}\label{eq:8}
W(z)=\exp\left(\int_{\mathbb T}\frac{\zeta+z}{\zeta-z}\log\omega(\zeta)\,dm(\zeta)\right).
\end{equation}
whose boundary values satisfy \(|W|=\omega\) almost everywhere on \(\mathbb T\).

The following two results from \cite{AP12} give equivalent characterizations of \(A_\infty\)
weights in terms of the associated outer function and Littlewood-Paley type estimates, respectively.


\begin{theoremd}[Aleman-Pel\'aez]\label{thm:2.13}
Let \(\omega\) be a positive integrable weight on \(\mathbb T\) with \(\log\omega\in L^1(\mathbb T)\), let \(0<p<\infty\), and let \(W\) be the outer function given by \eqref{eq:8}. Then the following assertions are equivalent:
\begin{enumerate}
\item[(i)] \(\omega\in A_\infty\).
\item[(ii)] \(\log W\in \mathcal B\) and
  \begin{equation}
|W(z)|\asymp \frac{1}{m(I_z)}
    \int_{I_z}\omega(\zeta)\,dm(\zeta),
    \qquad z\in\mathbb D.
\label{eq:9}
\end{equation}
\item[(iii)] For every \( f \in H(\mathbb{D}) \), one has
\[
\|W^{1/p}f\|_{H^{p}(\mathbb{D})}^p  \asymp |f(0)|^p
 + \int_{\mathbb T}\left( \int_{\Gamma(\zeta)} |W(z)|^{2/p} |f'(z)|^2 \, dA(z) \right)^{p/2} dm(\zeta).
\]
\item[(iv)]For every \( f \in H(\mathbb{D}) \), one has
\[
\|W^{1/p}f\|_{H^{p}(\mathbb{D})}^p \asymp |f(0)|^p + \int_{\mathbb{D}} |f(z)|^{p-2} |f'(z)|^2 |W(z)| \log \frac{1}{|z|} \, dA(z).
\]
\end{enumerate}
\end{theoremd}

\begin{remark}
Let \(1<p<\infty\), \(\omega\in A_{p}\), and let \(W\) is the outer function given by \eqref{eq:8}.
We recall that (see \cite{GZ19})
\begin{equation}\label{eq:10}
f\in H_\omega^p(\mathbb D)\quad\Longleftrightarrow\quad W^{1/p}f\in H^p(\mathbb D).
\end{equation}
Combining Theorem \ref{thm:2.13} with  \eqref{eq:10}, we obtain
\begin{equation}
\|f\|_{H_\omega^{p}(\mathbb{D})}^p \asymp |f(0)|^p+ \int_{\mathbb T}\left( \int_{\Gamma(\zeta)} |W(z)|^{2/p} |f'(z)|^2 \, dA(z) \right)^{p/2} dm(\zeta).
\label{eq:12}
\end{equation} 
and
\begin{equation}\label{eq:13}
\|f\|_{H_\omega^{p}(\mathbb{D})}^p \asymp |f(0)|^p + \int_{\mathbb{D}} |f(z)|^{p-2} |f'(z)|^2 \omega(I_{z}) \, dA(z).
\end{equation}
\end{remark}

\vskip 8mm
\section{Proof of Theorem~\ref{thm:1.1}}
\vskip 8mm

The next lemma provides the measurable selection required for the
sharpness argument.

\begin{lemma}\label{lem:3.1}
Let \(f\in L^1(\mathbb T)\). Then there exists a measurable function \(r_f:\mathbb T\to(0,1)\) such that
\begin{equation}\label{eq:15}
|P[f](r_f(\zeta)\zeta)|\ge \frac{1}{2}M_{\mathrm{rad}}P[f](\zeta)
\end{equation}
for \(m\)-almost every \(\zeta\in\mathbb T\).
\end{lemma}
\begin{proof}
Let \(\{r_n\}_{n\ge1}\) be a countable dense subset of \((0,1)\). For each \(\zeta\in\mathbb T\), continuity gives
\[
M_{\mathrm{rad}}P[f](\zeta)=\sup_{0<r<1}|P[f](r\zeta)|=\sup_{n\ge1}|P[f](r_n\zeta)|.
\]
Thus \(M_{\mathrm{rad}}P[f]\) is  measurable function. Let
\[
E=\{\zeta\in\mathbb T:M_{\mathrm{rad}}P[f](\zeta)<\infty\}.
\]
Since \(f\in L^1(\mathbb T)\), the weak-type \((1,1)\) estimate for the radial Poisson maximal operator gives \(m(\mathbb T\setminus E)=0\).
For \(\zeta\in E\), define
\[
n(\zeta)=\min\bigl\{n\ge1:|P[f](r_n\zeta)|\ge \frac{1}{2} M_{\mathrm{rad}}P[f](\zeta)\bigr\}.
\]
Choose \(r_0\in(0,1)\setminus\{r_n:n\ge1\}\), and set
\[
r_f(\zeta)=
\begin{cases}
r_{n(\zeta)},&\zeta\in E,\\
r_0,&\zeta\in E^c.
\end{cases}
\]
Since the defining set for \(n_f(\zeta)\) is non-empty at a.e \(\zeta\in\mathbb{T}\), \eqref{eq:15} follows directly from the definition.
We now show that \( r_{f} \) is measurable.  Since \(r_f\) takes values in the countable set \(\{r_n\}_{n\ge1}\), it remains only to check the level sets. For each \(n\ge1\),
\[
\begin{aligned}
r_f^{-1}(\{r_n\})={}&\{\zeta\in\mathbb T:|P[f](r_n\zeta)|\ge\frac{1}{2} M_{\mathrm{rad}}P[f](\zeta)\}\\
&{}\cap\bigcap_{j=1}^{n-1}\{\zeta\in\mathbb T:|P[f](r_j\zeta)|<\frac{1}{2} M_{\mathrm{rad}}P[f](\zeta)\},
\end{aligned}
\]
in which all sets on the right-hand side are measurable. Since \(r_f^{-1}(\{r_0\})=E^c\), which is measurable. Thus \(r_f\) is measurable. 
\end{proof}

The following standard change-of-variables formula is used in the
construction of the pushforward measure. 
\begin{lemma}[\cite{Ta11}]\label{lem:3.2}
 Let \((X, \Sigma_X)\) and \((Y, \Sigma_Y)\) be measurable spaces, \(\Phi : X \to Y\) a measurable map, and \(\nu\) a measure on \(X\). The pushforward measure \(\mu = \Phi_{\ast}\nu\) is defined by
\[
 \mu(A) := \nu(\Phi^{-1}(A)), \quad A \in \Sigma_Y.
\]
Then, for every measurable function \(g: Y \to [0, \infty]\), we have
\[
\int_Y g(y) \, d\mu(y) = \int_X g(\Phi(x)) \, d\nu(x).
\] 
\end{lemma}

Now we are going to prove Theorem~\ref{thm:1.1}.

\begin{proof}[Proof of Theorem~\ref{thm:1.1}]
For \(z\in\mathbb{D}\), a simple calculation shows that there exists \(\sigma\) such that \(z\in \Gamma_{\sigma}(\zeta)\) for all  \(\zeta\in I_{z}\). For any \(\lambda>0\), let
\[E_{\lambda}=\{\zeta\in\mathbb{T}:N(P[f])(\zeta)>\lambda\}.\]
Since \(N(P[f])\) is lower semicontinuous, the set \(E_{\lambda}\) is open. Write \(E_{\lambda}=\bigcup_{j} I_{j}\) as a disjoint union of arcs. 
If \(|P[f](z)|>\lambda,\)  then for every  \(\zeta\in I_{z}\) we have 
\[
N(P[f])(\zeta)=\sup_{w\in\Gamma_{\sigma}(\zeta)}|P[f](w)|\geq|P[f](z)|>\lambda.
\]
Thus \(I_{z}\subset E_{\lambda}\).
Since \(I_{z}\) is connected, it must be contained in one of the component arcs \(I_{j}\). Thus, \(z\in S(I_{z})\subset S(I_{j})\) and then 
\[
\{z\in\mathbb{D}, ~|P[f](z)|>\lambda\}\subset\bigcup\limits_{j} S(I_{j}).
\]
Using the $(\omega,1)$-Carleson measure condition, we obtain
\begin{align*}
 \mu(\{z\in\mathbb{D}:|P[f](z)|>\lambda\}) &\leq \sum\limits_{j}\mu(S({I_{j})})
 \leq 
 \|\mu\|_{\mathrm{Car}(\omega)}~\omega(E_{\lambda}).
\end{align*}
The layer-cake formula gives
\begin{align*}
 \int_{\mathbb{D}}|P[f](z)|^{p}d\mu(z)&= \int_{0}^{+\infty}p\lambda^{p-1}\mu\{z\in\mathbb{D}, ~|P[f](z)|>\lambda\}d\lambda\\
 &\leq \|\mu\|_{\mathrm{Car}(\omega)}\int_{0}^{+\infty}p\lambda^{p-1}\omega(\{\zeta\in\mathbb{T}:N(P[f])(\zeta)>\lambda\})d\lambda\\
 &= \|\mu\|_{\mathrm{Car}(\omega)}\int_{\mathbb{T}} |N(P[f])(\zeta)|^{p}\omega(\zeta)dm(\zeta).
\end{align*}
By \cite[Lemma~2.2]{GM05}, there exists a constant \(C>0\) such that
\[
N(P[f_{\delta}])(\zeta)\le C\,Mf_{\delta}(\zeta),\qquad \zeta\in\mathbb T.
\]
Consequently, for \(1<p<\infty\) and \(\omega\in A_p\), \eqref{eq:1} gives
\begin{equation}\label{eq:16}
 \|P\|_{L_{\omega}^{p}(\mathbb{T})\rightarrow L^p(\mu)} 
 \lesssim \|\mu\|^{1/p}_{\mathrm{Car}(\omega)}[\omega]^{1/(p-1)}_{A_{p}}.
\end{equation}

Fix \(\omega\in A_{p}\) and \(f\in L_\omega^{p}(\mathbb{T})\). Choose \(r_{f}\) as in Lemma \ref{lem:3.1} so that
\begin{equation}\label{eq:17}
\bigl|P[f]\bigl(r_{f}(\zeta)\zeta\bigr)\bigr|\ge \frac12\, M_{\mathrm{rad}}P[f](\zeta),\quad a.e. ~\zeta\in\mathbb{T}.
\end{equation}

Define \(\Phi_{f}(\zeta)=r_{f}(\zeta)\zeta\), which is measurable. The pushforward measure \(\mu_{f} := (\Phi_{f})_{\ast}\nu\) on \(\mathbb{D}\) is defined by
\[
\mu_{f}(A) := \nu(\Phi_{f}^{-1}(A))
\]
for Borel sets $A\subset \mathbb{D}$, where $d\nu=\omega\, dm$. We claim that \(\mu_{f}\) is $(\omega,1)$-Carleson measure. In fact, for every arc \(I\subset\mathbb{T}\),
\[
\Phi_{f}^{-1}(S(I))=\{\zeta\in\mathbb{T}, r_{f}(\zeta)\zeta\in S(I)\}\subset \{\zeta\in\mathbb{T}, \zeta\in I\}=I
\]
and hence
\[
\mu_{f}(S(I)) = \nu(\Phi_{f}^{-1}(S(I))) \leq \nu(I) = \int_I \omega(\zeta) \, dm(\zeta) = \omega(I).
\]
Since \(\mu_f(\mathbb D)=\omega(\mathbb T)\), we in fact have \(\|\mu_f\|_{\mathrm{Car}(\omega)}=1\).
By Lemma \ref{lem:3.2}, for every measurable \(g \geq 0\),
\[
\int_{\mathbb{D}} g(z) \, d\mu_{f}(z) = \int_{\mathbb{T}} g(\Phi_{f}(\zeta)) \, d\nu(\zeta).
\]
Taking \(g(z) = |P[f](z)|^p\) and using \eqref{eq:17}, 
\begin{align*}
\int_{\mathbb{D}} |P[f](z)|^p \, d\mu_{f}(z)
&=  \int_{\mathbb{T}}|P[f](r_{f}(\zeta)\zeta)|^p \omega(\zeta) \, dm(\zeta) \\
&\geq  2^{-p} \int_{\mathbb{T}} |M_{\text{rad}} P[f](\zeta)|^p \, \omega(\zeta) \, dm(\zeta). 
\end{align*}
Therefore
\begin{equation}\label{eq:18}
\|P[f]\|_{L^{p}(\mu_{f})} \geq \frac{1}{2} \|M_{\text{rad}} P[f]\|_{L_\omega^{p}(\mathbb{T})}.
\end{equation}

Now let \(0<\delta<1\) and \(\zeta=e^{i\theta}\). Write 
$$
\omega_{\delta}(\zeta)=|\theta|^{(p-1)(1-\delta)},\,\, 
f_{\delta}(\zeta)=|\theta|^{-1+\delta}\chi_{(0,1]}(\theta).
$$
A standard computation shows that
\(f_{\delta}\in L_{\omega_{\delta}}^{p}(\mathbb T)\) and \([\omega_{\delta}]_{A_p}\asymp\left(\frac{1}{\delta}\right)^{p-1}.\)
Moreover,
\begin{equation}\label{eq:19}
Mf_{\delta}(\zeta)\geq\frac{1}{\theta}\int_{0}^{\theta}|t|^{-1+\delta}\,dt=\frac{\theta^{-1+\delta}}{\delta}\geq\frac{f_{\delta}(\zeta)}{\delta}.
\end{equation}
Since \(f_{\delta}\geq0\), 
by \cite{Ru80} there exists a constant \(C>0\) such that
\[
M_{\mathrm{rad}}P[f](\zeta)\geq C Mf(\zeta),\quad \zeta\in\mathbb T,
\]
which, together with
\eqref{eq:18} and \eqref{eq:19}, yields
\begin{equation}\label{eq:20}
\begin{aligned}
\|P[f_\delta]\|_{L^p(\mu_{f_\delta})}
&\geq\frac12\|M_{\rm rad}P[f_\delta]\|_{L_{\omega_\delta}^p(\mathbb T)}  \\
&\gtrsim\|M f_\delta\|_{L_{\omega_\delta}^p(\mathbb T)}  \\
&\geq\frac{1}{\delta}\|f_{\delta}\|_{L_{\omega_{\delta}}^p(\mathbb T)}\\
&\gtrsim\|\mu_{f_\delta}\|_{\operatorname{Car}(\omega_\delta)}[\omega_\delta]_{A_p}^{1/(p-1)}\|f_\delta\|_{L_{\omega_\delta}^p(\mathbb T)} .
\end{aligned}
\end{equation}
Assume that the exponent \(1/(p-1)\) can be improved. Then, for some
\(\epsilon>0\),
\begin{equation}\label{eq:21}
\|P[f]\|_{L^p(\mu)}\lesssim\|\mu\|_{\operatorname{Car}(\omega)}^{1/p}[\omega]_{A_p}^{1/(p-1)-\epsilon}\|f\|_{L_\omega^p(\mathbb T)}
\end{equation}
holds uniformly for all \(\omega\in A_p\), \(\omega\)-Carleson measures
\(\mu\), and \(f\in L_\omega^p(\mathbb T)\). Applying this estimate with \((\omega,\mu,f)=(\omega_\delta,\mu_{f_\delta},f_\delta)\)
and comparing \eqref{eq:20} with \eqref{eq:21} gives
\[
 [\omega_\delta]_{A_p}^{1/(p-1)}\lesssim [\omega_\delta]_{A_p}^{1/(p-1)-\epsilon}.
\]
Hence \( [\omega_\delta]_{A_p}^{\epsilon}\lesssim 1,\) which contradicts
\[
[\omega_\delta]_{A_p}\asymp\delta^{1-p}\to\infty,\, \delta\to 0.
\]
Therefore, the exponent \(1/(p-1)\) is optimal.
\end{proof}

\vskip 8mm
\section{Two-weight maximal theorems}
\vskip 8mm

The proof of Theorem~\ref{thm:1.2} relies heavily on properties of the weighted maximal function introduced by H\"ormander~\cite{Ho67}. 

For \(z\in\mathbb{D}\setminus\{0\}\), denote by \(I_z\) the arc centered at \(z/|z|\) with \(m(I_z)=1-|z|\), and let \(I_0=\mathbb{T}\). Let \(\nu\) be a positive Borel measure on \(\mathbb{T}\). For \(f \in L^1_{\nu}(\mathbb{T})\), define
\[
\widetilde{M}_{\nu}f(z):=\sup_{I \supset I_z}\frac{1}{\nu(I)}\int_I |f(\zeta)|\,d\nu(\zeta), \qquad z \in \mathbb{D},
\]
where the supremum is taken over all arcs \(I \subset \mathbb{T}\) containing  \(I_z\). In particular, we write $\widetilde{M}_{\nu}=\widetilde{M}_{\omega}$ if $d\nu=\omega\,dm$ and $\widetilde{M}_{\nu}=\widetilde{M}$ if $d\nu=dm$.


\begin{lemma}\label{lem:4.1}
Let \(f\in L^1(\mathbb T)\). Then
\[
 |P[f](z)|\le\frac{1+5|z|}{1+|z|}\widetilde M f(z),\, z\in\mathbb D.
\]
\end{lemma}

\begin{proof}
Fix \(z=re^{i\theta}\in\mathbb D\). Set
\[
\gamma(t)=\frac1{2t}\int_{-t}^{t}f(e^{i(\theta-u)})\,du,\, 0<t\le \pi.
\]
The Poisson integral formula shows 
\begin{align*}
P[f](re^{i\theta})
&=\frac1{2\pi}\int_{-\pi}^{\pi}P_r(t)f(e^{i(\theta-t)})\,dt  \\
&=\frac1{2\pi}\int_0^\pi P_r(t)\,d(2t \gamma(t))\\
&=\frac{1-r}{1+r}\gamma(\pi) -\frac1\pi\int_0^\pi tP'_r(t)\gamma(t)\,dt .
\end{align*}
Therefore
\begin{equation}
\begin{aligned}
|P[f](re^{i\theta})|
&\le 
\frac{1-r}{1+r}|\gamma(\pi)| + I_{1} + I_{2},
\end{aligned}
\label{eq:22}
\end{equation}
where
$$
I_{1}=\frac{1}{\pi}\int_{0}^{\pi(1 - r)}|tP^{\prime}_{r}(t)\gamma(t)|dt,\,\,\,
I_{2}=\frac{1}{\pi}\int_{\pi(1 - r)}^{\pi}|tP^{\prime}_{r}(t)\gamma(t)|dt.
$$
Let \(J_{t}=\{\zeta=e^{iu}\in\mathbb{T}: |u-\theta|<t\}.\) Then \(m(J_{t})=t/\pi\). Thus, for \(\pi(1-r) \leq t \leq \pi\) we have that \(J_t\supset I_z\) and then 
\[
|\gamma(t)|\leq \frac{1}{2t} \int_{\theta-t}^{\theta+t} |f(e^{iu})| du= \frac{1}{m(J_{t})} \int_{J_{t}} |f(\zeta)| dm(\zeta)\leq \widetilde{M}f(z).
\]
A simple calculation shows that
\begin{align*}
\int_{0}^{\pi} |tP'_r(t)| dt
= \int_{0}^{\pi}\frac{t2r(1 - r^2)\sin t}{(1 - 2r \cos t+ r^2 )^2}dt
= \frac{2\pi r}{1+r}.
\end{align*}
Thus
\begin{equation}
I_{2}\leq\widetilde{M}f(z)\frac{1}{\pi}\int_{\pi(1 - r)}^{\pi}|tP^{\prime}_{r}(t)|dt\leq\frac{2r}{1+r}\widetilde{M}f(z).
\label{eq:23}
\end{equation}
For \( 0<t < \pi(1 - r) \), we have
 \(J_{t} \subset I_z\). Hence, 
\[|\gamma(t)|\leq \frac{1}{m(J_{t})} \int_{J_{t}} |f(\zeta)| dm(\zeta)\leq\frac{m(I_z)}{m(J_t)}\widetilde{M}f(z) = \frac{\pi(1-r)}{t}\widetilde{M}f(z).\]
Therefore,
\begin{equation}
I_{1}\leq\widetilde{M}f(z)(1-r)\int_{0}^{\pi}|P^{\prime}_{r}(t)|dt=\frac{4r}{1+r}\widetilde{M}f(z).
\label{eq:24}
\end{equation}
Combining \eqref{eq:22}, \eqref{eq:23}, and \eqref{eq:24}, we obtain
\begin{align*}
 |P[f](re^{i\theta})|
 \le\left(\frac{1-r}{1+r}+\frac{4r}{1+r}+\frac{2r}{1+r}\right)\widetilde M f(re^{i\theta})=\frac{1+5r}{1+r}\widetilde M f(re^{i\theta}),
\end{align*}
which proves the desired estimate.
\end{proof}

The following lemma is essentially known and will be used in the proof of Theorem~\ref{thm:1.2}. Here, we give an alternative proof based on the H\"ormander maximal function and include the details for completeness.
\begin{lemma}\label{lem:4.2}
Let \(1<p<\infty\) and \(\omega\in A_{p}\). If \( f \in H_{\omega}^{p}(\mathbb{D}), \) then 
\begin{equation}
|f(z)| \leq \frac{1+5|z|}{1+|z|}[\omega]_{A_p}^{1/p}\frac{\|f\|_{H_{\omega}^{p}(\mathbb{D})}}{ (\omega(I_{z}))^{1/p}}
\label{eq:25}
\end{equation}
for all \(z\in\mathbb{D}.\) 
\end{lemma}

\begin{proof}
For any arc \(I\subset \mathbb{T}\), H\"older's inequality gives
\begin{equation}
\frac{1}{|I|}\int_{I}|f(\zeta)|\,dm(\zeta)\leq [\omega]_{A_p}^{1/p} \left( \frac{1}{\omega(I)} \int_I |f(\zeta)|^p \omega(\zeta) \, dm(\zeta)\right)^{1/p}.
\label{eq:26}
\end{equation}
Note that $P[f](z)=f(z)$ for $f\in H_{\omega}^{p}(\mathbb{D}), 1<p<\infty$; see \cite{SW73}. By Lemma \ref{lem:4.1}, for $z\in\D$ we obtain 
\begin{align*}
|f(z)|=|P[f](z)| &\leq \frac{1+5|z|}{1+|z|}[\omega]_{A_p}^{1/p} \sup _{I\supset I_{z}}\left( \frac{1}{\omega(I)} \int_I |f(\zeta)|^p \omega(\zeta) \, dm(\zeta)\right)^{1/p}\\
&\leq \frac{1+5|z|}{1+|z|}[\omega]_{A_p}^{1/p}\frac{\|f\|_{H_{\omega}^{p}(\mathbb{D})}}{\inf_{I\supset I_{z}} (\omega(I))^{1/p}}\\
&= \frac{1+5|z|}{1+|z|}[\omega]_{A_p}^{1/p}\frac{\|f\|_{H_{\omega}^{p}(\mathbb{D})}}{ (\omega(I_{z}))^{1/p}}.
\end{align*}
\end{proof}

A positive Borel measure \(\nu\) on \(\mathbb T\) is called doubling
if there exists a constant \(C>0\) such that
\[
\nu(2I)\le C\nu(I)
\]
for every arc \(I\subset\mathbb T\). 
The problem of determining whether \(\widetilde{M}_{\nu}\) is bounded from \(L^{p}(\mathbb{T},\nu)\) into \(L^{q}(\mathbb{D},\mu)\) is a two-weight norm problem. 
The following two-weight theorem is the main tool for the sufficiency part of the Theorem \ref{thm:1.2} (I) which is of independent interest.

\begin{theorem}\label{thm:4.3}
Let \(1<p\leq q<\infty\), and let \(\mu\) be a positive Borel measure on \(\mathbb{D}\). Suppose that \(\nu\) is a doubling measure on \(\mathbb{T}\). Then \(\widetilde{M}_{\nu}:L^{p}(\nu)\rightarrow L^{q}(\mu) \) is bounded if and only if 
\[
\sup_{I\subset\mathbb{T}}\frac{\mu(S(I))}{(\nu(I))^{q/p}}<\infty.
\]
Moreover, 
\begin{equation}
\|\widetilde{M}_{\nu}\|_{L^{p}(\nu)\rightarrow L^q(\mu)}\asymp \|\mu\|^{1/q}_{\mathrm{Car}(\nu,q/p)}.
\label{eq:27}
\end{equation}
\end{theorem}

\begin{proof} 
Assume first that \(\widetilde M_\nu:L^p(\nu)\to L^q(\mu)\) is bounded.
For arc \(I\subset\mathbb{T}\) and \(z\in S(I)\), one has \(I_z\subset 2I\). Hence
\[
\widetilde M_\nu(\chi_{2I})(z)\ge
\frac{1}{\nu(2I)}\int_{2I}\chi_{2I}\,d\nu=1 .
\]
Therefore, by the doubling property of \(\nu\),
\begin{align*}
\mu(S(I))
&\le
\int_{S(I)}|\widetilde M_\nu(\chi_{2I})(z)|^q\,d\mu(z)\\
&\le
\|\widetilde M_\nu\|_{L^p(\nu)\to L^q(\mu)}^q\|\chi_{2I}\|^{q}_{L^{p}(\nu)}\\
&\le
\|\widetilde M_\nu\|_{L^p(\nu)\to L^q(\mu)}^q\nu(2I)^{q/p}\\
&\lesssim
\|\widetilde M_\nu\|_{L^p(\nu)\to L^q(\mu)}^q\nu(I)^{q/p},
\end{align*}
which gives
\[
\|\mu\|_{\mathrm{Car}(\nu,q/p)}\lesssim\|\widetilde M_\nu\|_{L^p(\nu)\to L^q(\mu)}^q .
\]

Conversely, assume that $\mu$ is \((\nu, q/p)\)-Carleson measure on \(\mathbb{D}\).
We first prove a weak-type estimate. For \(f\in L^1(\nu)\) and \(\lambda>0\), set
\[
E_\lambda=\{z\in\mathbb{D}:\widetilde M_\nu f(z)>\lambda\}.
\]
For \(\epsilon>0\), define
\[
A_\lambda^\epsilon=\left\{z\in\mathbb{D}:\int_{I_z}|f|\,d\nu>\lambda\bigl(\epsilon+\nu(I_z)\bigr) \right\}
\]
and
\[
B_\lambda^\epsilon=\left\{z\in\mathbb{D}:I_z\subset I_w\text{ for some }w\in A_\lambda^\epsilon\right\}.
\]
Observe that the sets \(B^{\epsilon}_{\lambda}\) expand as \(\epsilon\rightarrow0\) and \(E_\lambda=\bigcup_{\epsilon>0}B_\lambda^\epsilon .\)
Indeed, if \(z\in E_\lambda\), then for some arc \(I_w\supset I_z\),
\[
\int_{I_w}|f|\,d\nu>\lambda\nu(I_w),
\]
and hence \(z\in B_\lambda^\epsilon\) for a sufficiently small \(\epsilon>0\). On the other hand, if \(z\in B_\lambda^\epsilon\), then for some \(w\in A_\lambda^\epsilon\) with \(I_z\subset I_w\),
\[
\widetilde M_\nu f(z)\ge\frac{1}{\nu(I_w)}\int_{I_w}|f|\,d\nu>\lambda\left(1+\frac{\epsilon}{\nu(I_w)}\right)>\lambda .
\]
Thus, by monotone convergence,
\[
\mu(E_\lambda)=\lim_{\epsilon\to0}\mu(B_\lambda^\epsilon).
\]

We next claim that \(A_\lambda^\epsilon\) contains no infinite sequence
\(\{z_n\}\) for which the arcs \(I_{z_n}\) are pairwise disjoint. Otherwise
\begin{equation}\label{eq:28}
\sum_n\lambda\bigl(\epsilon+\nu(I_{z_n})\bigr)\le\sum_n\int_{I_{z_n}}|f|\,d\nu\le\|f\|_{L^1(\nu)},
\end{equation}
which is impossible since each term on the left side of \eqref{eq:28} is bounded below by \(\lambda\epsilon\).
We now use covering lemma \cite[P.161]{Du70} to find \(z_1,\dots,z_m\in A_\lambda^\epsilon\) such that the arcs \(I_{z_n}\) are  disjoint and
\[
A_\lambda^\epsilon\subset\bigcup_{n=1}^m\{z:I_z\subset J_{z_n}\},
\]
where \(J_{z_n}\) is the arc with the same center as \(I_{z_n}\) and length \(5|I_{z_n}|\). Consequently,
\[
B_\lambda^\epsilon\subset\bigcup_{n=1}^m\{z:I_z\subset J_{z_n}\}.
\]
Using the Carleson condition and the doubling property of \(\nu\), we obtain
\begin{align*}
\mu(B_\lambda^\epsilon)
&\le\sum_{n=1}^m\mu\bigl(\{z:I_z\subset J_{z_n}\}\bigr)      \\
&\le\sum_{n=1}^m \mu(S(J_{z_n}))                 \\
&\lesssim\|\mu\|_{\mathrm{Car}(\nu,q/p)}\sum_{n=1}^m \nu(I_{z_n})^{q/p}              \\
&\le\|\mu\|_{\mathrm{Car}(\nu,q/p)}\left(\sum_{n=1}^m \nu(I_{z_n})\right)^{q/p}.
\end{align*}
Combining this with \eqref{eq:28} and letting \(\epsilon\to0\) gives
\begin{equation}\label{eq:29}
\mu(E_\lambda)\le C\|\mu\|_{\mathrm{Car}(\nu,q/p)}\left(\frac{1}{\lambda}\int_\mathbb{T} |f(\zeta)|\,d\nu(\zeta)\right)^{q/p}.
\end{equation}

We now derive the strong-type estimate. For \(\lambda>0\), set
\[
f_1=f\chi_{\{|f|>\lambda/2\}},\qquad f_2=f\chi_{\{|f|\le \lambda/2\}}.
\]
Then 
\(\widetilde M_\nu f\le \widetilde M_\nu f_{1}+\widetilde M_\nu f_{2}\), while
\(\widetilde M_\nu f_2\le \frac{\lambda}{2}.\)
Hence, by \eqref{eq:29},
\begin{align*}
\mu\bigl(\{z\in\mathbb{D}:\widetilde M_\nu f(z)>\lambda\}\bigr)
&\le\mu\bigl(\{z\in\mathbb{D}:\widetilde M_\nu f_1(z)>\lambda/2\}\bigr)  \\
&\le C\|\mu\|_{\mathrm{Car}(\nu,q/p)}\left(\frac{2}{\lambda}\int_{\{|f|>\lambda/2\}}|f(\zeta)|\,d\nu(\zeta)\right)^{q/p}.
\end{align*}
Put \(r=q/p\ge1\). By the layer-cake formula and Minkowski's inequality,
\begin{align*}
\int_\mathbb{D} |\widetilde M_\nu f(z)|^q\,d\mu(z)
&=\int_0^\infty q\lambda^{q-1}\mu\bigl(\{z\in\mathbb{D}:\widetilde M_\nu f(z)>\lambda\}\bigr)\,d\lambda \\
&\le C\|\mu\|_{\mathrm{Car}(\nu,q/p)}\int_0^\infty q\lambda^{q-1-r}\left(2\int_{\{|f|>\lambda/2\}}|f(\zeta)|\,d\nu(\zeta)\right)^rd\lambda \\
&\le C\|\mu\|_{\mathrm{Car}(\nu,q/p)}\left[\int_\mathbb{T} 2|f(\zeta)|\left(\int_0^{2|f(\zeta)|}q\lambda^{q-1-r}\,d\lambda\right)^{1/r}d\nu(\zeta)\right]^r \\
&\lesssim\|\mu\|_{\mathrm{Car}(\nu,q/p)}\left(\int_\mathbb{T} |f(\zeta)|^p\,d\nu(\zeta)\right)^{q/p}.
\end{align*}
Therefore
\[
\|\widetilde M_\nu \|_{L^p(\nu)\rightarrow L^q(\mu)}\lesssim\|\mu\|^{1/q}_{\mathrm{Car}(\nu,q/p)}.
\]
\end{proof}

\begin{corollary}\label{cor:4.4}
Let \(1<p\le q<\infty\), \(1<\alpha<\infty\),\(\omega\in A_\alpha\), and let \(\mu\) be a positive Borel measure on \(\mathbb D\).
Then \(\widetilde M_\omega:L_\omega^p(\mathbb T)\longrightarrow L^q(\mu)\) is bounded if and only if \(\mu\) is \((\omega,q/p)\)-Carleson. Moreover,
\[
\|\widetilde M_\omega\|_{L_\omega^p(\mathbb T)\to L^q(\mu)}\asymp\|\mu\|_{\mathrm{Car}(\omega,q/p)}^{1/q}.
\]
\end{corollary}

\begin{proof}
Let \(d\nu(\zeta)=\omega(\zeta)\,dm(\zeta)\). Since
\(\omega\in A_\alpha\), the measure \(\nu\) is doubling. The assertion follows by Theorem~\ref{thm:4.3}.
\end{proof}

The next lemma transfers the estimate from the weighted maximal operator \(\widetilde M_\omega\) to
the unweighted  maximal operator \(\widetilde M\).

\begin{lemma}\label{lem:4.5}
Let \(1<p\le q<\infty\), \(\omega\in A_p\), and let \(\mu\) be a positive Borel measure on \(\mathbb D\). Then \(\widetilde M:L_\omega^p(\mathbb T)\longrightarrow L^q(\mu)\) is bounded if and only if \(\mu\) is \((\omega,q/p)\)-Carleson. Moreover,
\[
\|\widetilde M\|_{L_\omega^p(\mathbb T)\to L^q(\mu)}\asymp \|\mu\|_{\mathrm{Car}(\omega,q/p)}^{1/q}.
\]
\end{lemma}

\begin{proof}
The necessity follows by testing the estimate on \(f=\chi_{2I}\).
Conversely, suppose that \(\mu\) is an \((\omega,q/p)\)-Carleson measure. Since
\(\omega\in A_p\), by {  Lemma \ref{lem:2.2}} there exists \(1<\gamma<p\) such that
\(\omega\in A_\gamma\). Hence \eqref{eq:26} gives
\begin{equation}\label{eq:30}
\widetilde M f(z)\le[\omega]_{A_\gamma}^{1/\gamma}\bigl(\widetilde M_\omega(|f|^\gamma)(z)\bigr)^{1/\gamma}.
\end{equation}
Set \(g=|f|^\gamma\). Since
\[
\frac{q/\gamma}{p/\gamma}=\frac{q}{p},
\]
Corollary~\ref{cor:4.4}, applied with exponents \(p/\gamma\) and \(q/\gamma\),
yields
\begin{equation}
\|\widetilde M_\omega(|f|^\gamma)\|_{L^{q/\gamma}(\mu)}\lesssim\|\mu\|_{\mathrm{Car}(\omega,q/p)}^{\gamma/q}\||f|^\gamma\|_{L^{p/\gamma}(\omega)}.
\label{eq:31}
\end{equation}
Combining \eqref{eq:30} and \eqref{eq:31}, we obtain
\begin{align*}
\|\widetilde M f\|_{L^q(\mu)}&\le[\omega]_{A_\gamma}^{1/\gamma}\left(\int_\mathbb{D}\bigl(\widetilde M_\omega(|f|^\gamma)(z)\bigr)^{q/\gamma}\,d\mu(z)\right)^{1/q} \\
&=[\omega]_{A_\gamma}^{1/\gamma}\|\widetilde M_\omega(|f|^\gamma)\|_{L^{q/\gamma}(\mu)}^{1/\gamma} \\
&\lesssim\|\mu\|_{\mathrm{Car}(\omega,q/p)}^{1/q}\||f|^\gamma\|_{L^{p/\gamma}(\omega)}^{1/\gamma} \\
&=\|\mu\|_{\mathrm{Car}(\omega,q/p)}^{1/q}\|f\|_{L_\omega^p(\mathbb{T})}.
\end{align*}
This proves the lemma.
\end{proof}

Since \(\omega\,dm\) is doubling whenever \(\omega\in A_p\), the following  standard maximal inequality for doubling measures [\cite{GCRF85}, Chapter II, Theorem 2.6].
\begin{lemma}\label{lem:2.11}
Let \(1<p,s<\infty\) and \(\omega\in A_p\). Then there exists \(C>0\) such that
\[
\int_{\mathbb T}(M_\omega f(\zeta))^s\omega(\zeta)\,dm(\zeta)\le C\int_{\mathbb T}|f(\zeta)|^s\omega(\zeta)\,dm(\zeta)
\]
for every \(f\in L_{\omega}^s(\mathbb{T})\).
\end{lemma}

We also use the following estimates for weighted Hardy spaces;
see, for instance, \cite[Proposition~3.2]{CFO14}.

\begin{lemma}\label{lem:4.6}
Let \(1<p<\infty,\omega\in A_{p}\).  For each \(a\in\mathbb D\), define \(f_a(z)=\left(\frac{1-|a|}{1-z\overline a}\right)^N,\) where \(N\) is large enough.
Then 
\begin{equation}\label{eq:32}
\| f_{a} \|_{H_{\omega}^{p}(\mathbb{D})}^p \asymp\omega(I_{a})
\end{equation}
and
\begin{equation}\label{eq:33}
|f_{a} (z)|\asymp 1,\quad z\in S(I_{a}).
\end{equation}
\end{lemma}

\begin{lemma}\label{lem:4.7}
Let \(1<p,s<\infty\), let \(\omega\in A_s\), and let \(\mu\) be a positive Borel measure on \(\mathbb D\). Then, for every \(\lambda>s\),
\[
\int_{\mathbb T}\left( \int_{\mathbb D} \left(\frac{1-|z|}{|1-\overline\zeta z|}\right)^\lambda d\mu(z)\right)^p
\omega(\zeta)\,dm(\zeta)
\asymp\int_{\mathbb T}
\mu(\Gamma(\zeta))^p\omega(\zeta)\,dm(\zeta).
\]
\end{lemma}

\begin{proof}
Let \(r=\max\{p,s\}\), and let \(\Gamma_\alpha\) denote the enlargement of \(\Gamma\) by a factor \(\alpha\ge1\).
Since \(\omega\in A_s\subseteq A_r\) and \(2p\le2r\), \cite[Proposition~3.2(i)]{MP17}, with \(n=1\) and outer exponent \(2p\), gives
\begin{equation}\label{eq:aperture-estimate}
\|\mu(\Gamma_\alpha(\cdot))\|_{L^p(\omega)}\lesssim\alpha^{r/p}\|\mu(\Gamma(\cdot))\|_{L^p(\omega)}.
\end{equation}
For each \(\zeta\in\mathbb T\), set
\[
A_0(\zeta)=\Gamma(\zeta),\qquad A_k(\zeta)=\Gamma_{2^k}(\zeta)\setminus\Gamma_{2^{k-1}}(\zeta),\quad k\ge1.
\]
These sets partition \(\mathbb D\), and
\[
|1-\overline\zeta z|\gtrsim 2^k(1-|z|),\qquad z\in A_k(\zeta),\quad k\ge0.
\]
By Minkowski's inequality and \eqref{eq:aperture-estimate},
\[
\begin{aligned}
\left\|  \int_{\mathbb D}  \left(\frac{1-|z|}{|1-\overline\zeta z|}\right)^\lambda  d\mu(z)\right\|_{L^p(\omega)}
&\lesssim\sum_{k=0}^{\infty}2^{-k\lambda}\|\mu(\Gamma_{2^k}(\cdot))\|_{L^p(\omega)}\\
&\lesssim\sum_{k=0}^{\infty}2^{-k(\lambda-r/p)}\|\mu(\Gamma(\cdot))\|_{L^p(\omega)}\\
&\lesssim\|\mu(\Gamma(\cdot))\|_{L^p(\omega)},
\end{aligned}
\]
since \(\lambda>s>\max\{1,s/p\}=r/p\). The reverse estimate follows from
\[
|1-\overline\zeta z|\lesssim1-|z|, \qquad z\in\Gamma(\zeta).
\]
\end{proof}

\vskip 8mm
\section{Proof of Theorem~\ref{thm:1.2}}
\vskip 8mm


\textbf{Boundedness of Theorem~\ref{thm:1.2} (I).} Assume the identity embedding \(I_d : H_{\omega}^{p}(\mathbb{D})\to L^{q}(\mu)\) is bounded.
For \(a\in\mathbb D\), consider the test functions 
\[f_a(z)=\left(\frac{1-|a|}{1-z\overline a}\right)^N,\] where \(N\) is large enough.
By \eqref{eq:33},
\begin{align*}
\mu(S(I_a))\lesssim\int_{S(I_a)}|f_a(z)|^{q}\,d\mu(z)\le\|f_a\|_{L^{q}(\mu)}^{q}.
\end{align*}
The boundedness assumption, together with \eqref{eq:32}, shows that the right side of the estimates above is controlled by 
\begin{align*}
\|I_{d}\|^{q}_{H_{\omega}^{p}(\mathbb{D})\rightarrow L^{q}(\mu)}\|f_a\|_{H_{\omega}^{p}(\mathbb{D})}^{q}\lesssim   \|I_{d}\|^{q}_{H_{\omega}^{p}(\mathbb{D})\rightarrow L^{q}(\mu)}\omega(I_a)^{q/p}.
\end{align*}
The desired estimate now follows by taking the supremum over \(a\in\mathbb D\), equivalently over arcs \(I\subset\mathbb T\), that is, 
\[
\|\mu\|_{\mathrm{Car}(\omega,q/p)}\lesssim\|I_{d}\|^{q}_{H_{\omega}^{p}(\mathbb{D})\rightarrow L^{q}(\mu)}.
\]

Conversely, assume that \(\mu\) is \((\omega,q/p)\)-Carleson measure. Let \(f\in H_{\omega}^{p}(\mathbb{D})\). By Lemma \ref{lem:4.1}, we have
\[
 |f(z)|=|P[f](z)|\lesssim \widetilde{M}f(z), \qquad z\in\mathbb D.
\]
Using Lemma \ref{lem:4.5}, we obtain
\begin{align*}
\left(\int_{\mathbb D}|f(z)|^q\,d\mu(z)\right)^{1/q}  
\lesssim \|\widetilde{M}f\|_{L^q(\mu)}
\lesssim \|\mu\|_{\operatorname{Car}(\omega,q/p)}^{1/q}\|f\|_{H_{\omega}^{p}(\mathbb{D})}.
\end{align*}
Taking the supremum over all \(f\in H_{\omega}^{p}(\mathbb{D})\) with
\(\|f\|_{H_{\omega}^{p}(\mathbb{D})}\leq 1\), we get
\[
\|I_d\|_{H_{\omega}^{p}(\mathbb{D})\to L^q(\mu)}
\lesssim
\|\mu\|_{\operatorname{Car}(\omega,q/p)}^{1/q}.
\]

\textbf{Compactness of Theorem~\ref{thm:1.2} (I).}
Assume the embedding operator \(I_d : H_{\omega}^{p}(\mathbb{D}) \to L^q(\mu)\) is compact. For each \(a \in \mathbb{D}\), consider the  test function 
\[
f_{a, p}(z)=\frac{(1-|a|)^{N}}{(1-\overline{a}z)^{N}(\omega(I_{a}))^{1/p}},
\]
 where \(N>1\) is chosen such that \(\|f_{a,p}\|_{H_{\omega}^{p}(\mathbb{D})}<\infty\).
Then the closure of set \(\{f_{a,p} : a \in \mathbb{D}\}\) is compact in \(L^q(\mu)\) by the assumption, and hence standard arguments yieds
\begin{equation}\label{eq:35}
\lim_{r \to 1^-} \sup_{a\in\mathbb{D}}\int_{\mathbb{D}\setminus\mathbb{D}(0,r)} |f_{a,p}(z)|^q d\mu(z) = 0,
\end{equation}
where $\mathbb{D}(0,r)=\{z\in\D: |z|<r\}$.
Let \(\omega'=\omega^{-1/(p-1)}\). By H\"older's inequality,
\begin{equation}\label{eq:36}
m(I)^p
\le \omega(I)\omega'(I)^{p-1}
\lesssim \omega(I).
\end{equation}
It follows that
\begin{equation}
\lim_{|a|\rightarrow1}f_{a,p}(z) =\lim_{|a|\rightarrow1}\frac{(1 - |a|)^{N}}{{(1 - \overline{a}z)^{N}\omega(I_{a})^{\frac{1}{p}}} }=0
\label{eq:37}
\end{equation}
uniformly on compact subsets of \(\mathbb{D}\). Given \(\epsilon>0\), by \eqref{eq:35} there exist \(r_{\epsilon}<1,\) such that 
\begin{align*}
\|f_{a,p}\|_{L^q(\mu)}^q &=\int_{\D(0,r_\epsilon)}|f_{a,p}(z)|^{q}d\mu(z)+\int_{\mathbb{D}\setminus\D(0,r_\epsilon)}| f_{a,p}(z) |^{q}d\mu(z)\\
 &\leq\mu(\D(0,r_\epsilon))\sup_{z\in\D(0,r_\epsilon)}|f_{a,p}(z)|^{q} +\epsilon.
\end{align*}
Thus, \eqref{eq:37} and \eqref{eq:33} imply 
\[
0 = \lim_{|a| \to 1^-} \|f_{a,p}\|_{L^q(\mu)}^q \geq \lim_{|a| \to 1^-} \int_{S(I_{a})} |f_{a,p}(z)|^q d\mu(z) \gtrsim \lim_{|I_{a}| \to 0} \frac{\mu(S(I_{a}))}{(\omega(I_{a}))^{\frac{q}{p}}}.
\]

Conversely, assume that \(\mu\) satisfies 
\begin{equation}
\lim_{|I|\to 0}\frac{\mu (S(I))}{\omega (I)^{q/p}}=0.
\label{eq:38}
\end{equation}
For \(0<r<1,\) define 
\[
d\mu_r(z)=\chi_{\{r \leq |z| < 1\}}(z) \, d\mu(z).
\]
Consequently
\[
\sup_{I\subset\mathbb{T}}\frac{\mu_r(S(I))}{\omega(I)^{q/p}}\leq\sup_{I\subset\mathbb{T}}\frac{\mu(S(I))}{\omega(I)^{q/p}},
\]
which shows that \(\mu_r\) is also \((\omega, q/p)\)-Carleson measure condition. By the boundedness part of (I), 
\[
\|f\|_{L^q(\mu_r)} \leq \|\mu_r\|^{1/q}_{\mathrm{Car}(\omega,q/p)}\|f\|_{H_{\omega}^{p}(\mathbb{D})},
\quad f \in H_{\omega}^{p}(\mathbb{D}).
\]
We claim that 
\begin{equation}\label{eq:39}
\lim_{r\to 1^-} \|\mu_r\|_{\mathrm{Car}(\omega,q/p)}=\lim_{r\to 1^-}\sup_{I \subset \mathbb{T}} \frac{\mu_r(S(I))}{(\omega(I))^{\frac{q}{p}}}=0.
\end{equation}
Let \(\{f_n\}\) be a bounded sequence in \(H_{\omega}^{p}(\mathbb{D})\). By Lemma \ref{lem:4.2} and Montel's theorem, 
there exists a subsequence \(\{f_{n_k}\}\) converging to some \(f \in H(\mathbb{D})\) uniformly on compact sets of \(\mathbb{D}\). For each $0<r<1$,  Fatou's lemma gives
\[
  \int_{\mathbb{T}} |f(r\zeta)|^p \, \omega(\zeta) \, dm(\zeta)  \leq \liminf_{k \to \infty} \int_{\mathbb{T}} |f_{n_k}(r\zeta)|^p \, \omega(\zeta) \, dm(\zeta) \lesssim \sup_{k}\|f_{n_k}\|^{p}_{{H_{\omega}^{p}(\mathbb{D})}} 
\]
Taking the supremum over \( 0<r <1 \), we obtain  \(f \in H_{\omega}^{p}(\mathbb{D})\). 
By \eqref{eq:39}, for \(\epsilon > 0\) there exists \(r_0 \in (0,1)\) such that \(\|\mu_r\|_{\mathrm{Car}(\omega,q/p)} \leq \epsilon\) for all \(r \geq r_0\). 
Moreover, we may choose \(n_0 \in \mathbb{N}\) such that \(|f_{n_k}(z) - f(z)|^q < \epsilon\) for all \(n_k \geq n_0\) and \(z \in \overline{D(0,r_0)}\). 
Then, setting \(g_{n_{k}}=f_{n_{k}}-f\), it follows that
\begin{align*}
\|g_{n_k}\|_{L^q(\mu)}^q &\leq \int_{\overline{D(0,r_{0})}}|g_{n_k}(z)|^{q}d\mu(z)+\int_{\mathbb{D}}|g_{n_k}(z)|^{q}d\mu_{r_0}\\
&\leq \sup_{z \in \overline{D(0,r_0)}}|g_{n_k}(z)|^q\mu(\mathbb{D}) +\|\mu_{r_{0}}\|_{\mathrm{Car}(\omega,q/p)} \|g_{n_k}\|_{ H_{\omega}^{p}(\mathbb{D})}^q \\
&\leq \epsilon \left( \mu(\mathbb{D}) + C \right), \quad n_k \geq n_0,
\end{align*}
for some constant \(C>0\). Thus, \(I_d :H_{\omega}^{p}(\mathbb{D})\to L^q(\mu)\) is compact.

Finally, we will prove \eqref{eq:39}. By the assumption \eqref{eq:38}, for a given \(\epsilon > 0\), there exists \(r_0 \in (0,1)\) such that
\begin{equation}
\frac{\mu(S(I))}{\omega(I)^{q/p}} < \epsilon
\label{eq:40}
\end{equation}
for all intervals \(I \subset \mathbb{T}\) with \(|I| \leq 1 - r_0\). Therefore, if \(r \geq r_0\), we have
\begin{equation}
\sup_{|I| \leq 1 - r_0} \frac{\mu_r(S(I))}{\omega(I)^{q/p}} \leq \sup_{|I| \leq 1 - r_0} \frac{\mu(S(I))}{\omega(I)^{q/p}} \leq \epsilon.
\label{eq:41}
\end{equation}
Now, let \(I\subset\mathbb T\) be an arc with \(|I|>1-r_0\). Choose an integer \(n\ge2\) such that
\[
        (n-1)(1-r_0)\le |I|<n(1-r_0).
\]
Divide \(I\) into consecutive equal length subarcs \(J_1,\ldots,J_n\). For each $k$, let \(I_k\) denote the arc concentric with \(J_k\) and of length \(1-r_0\). By our arc covering construction,

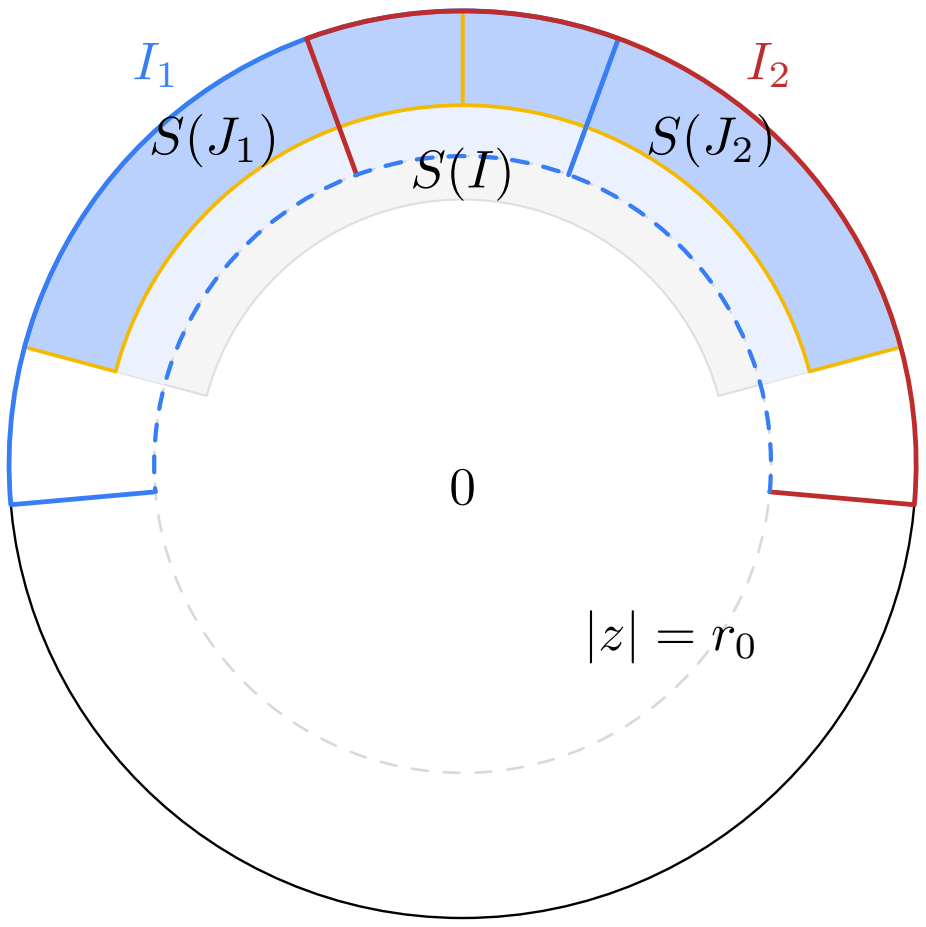
\begin{figure}[htbp]
\centering
\begin{tikzpicture}[scale=3, line cap=round, line join=round,
                    font=\footnotesize]
\definecolor{boxblue}{RGB}{55,125,245}
\definecolor{boxyellow}{RGB}{245,185,0}
\definecolor{boxred}{RGB}{190,45,45}

\def\rzero{0.68}
\def\rj{0.792}
\def\ri{0.584}

\filldraw[fill=gray!8, draw=gray!25, line width=0.4pt]
  (15:1) arc (15:165:1)
  -- (165:\ri) arc (165:15:\ri) -- cycle;

\fill[boxblue!10]
  (15:\rj) arc (15:165:\rj)
  -- (165:\rzero) arc (165:15:\rzero) -- cycle;

\foreach \a/\b in {15/90,90/165}{
  \filldraw[fill=boxblue!35, draw=boxyellow, line width=0.7pt]
    (\a:1) arc (\a:\b:1)
    -- (\b:\rj) arc (\b:\a:\rj) -- cycle;
}

\draw[black, line width=0.45pt] (0,0) circle (1);

\draw[boxblue, line width=0.9pt]
  (69.9:\rzero) -- (69.9:1)
  arc (69.9:185.1:1) -- (185.1:\rzero);

\draw[boxred, line width=0.9pt]
  (-5.1:\rzero) -- (-5.1:1)
  arc (-5.1:110.1:1) -- (110.1:\rzero);

\draw[gray!30, dashed, line width=0.5pt]
  (0,0) circle (\rzero);
\draw[boxblue, dashed, line width=0.8pt]
  (-5.1:\rzero) arc (-5.1:185.1:\rzero);

\node[text=boxblue] at (127.5:1.11) {$I_1$};
\node[text=boxred]  at (52.5:1.11)  {$I_2$};
\node at (127.5:0.90) {$S(J_1)$};
\node at (52.5:0.90)  {$S(J_2)$};
\node at (90:0.64)    {$S(I)$};
\node at (0,-0.05)    {$0$};
\node at (0.46,-0.38) {$|z|=r_0$};

\end{tikzpicture}
\end{figure}

\begin{equation}\label{eq:42}
 S(I)\cap\{z: |z|>r_0\} \subset \bigcup_{k=1}^n S(I_k), \qquad  \bigcup_{k=1}^n I_k\subset 2I.
\end{equation}
Therefore, for \(r\ge r_0\), \eqref{eq:42} and \eqref{eq:40} give
\begin{align*}
\mu_r(S(I))\le\mu_{r_0}(S(I))\le\sum_{k=1}^n \mu(S(I_k))\leq\epsilon\sum_{k=1}^n \omega(I_k)^{q/p}\le\epsilon\left(\sum_{k=1}^n \omega(I_k)\right)^{q/p}.                       
\end{align*}
Note that every point on $I$ is contained in at most two of the arcs $I_k$. Consequently,
$$
\sum_{k=1}^n \chi_{I_k}\le 2\chi_{2I}.
$$
Therefore,
\begin{align*}
\sum_{k=1}^n \omega(I_k)=\int_{\mathbb T}\sum_{k=1}^n \chi_{I_k}(\zeta)\omega(\zeta)\,dm(\zeta)
\le\epsilon2\omega(2I)\lesssim\epsilon~\omega(I).                       
\end{align*}
Hence
\begin{equation}\label{eq:43}
\sup_{|I|>1-r_0}\frac{\mu_r(S(I))}{\omega(I)^{q/p} }\lesssim \epsilon ,\quad r\ge r_0 .
\end{equation}
Together \eqref{eq:43} with \eqref{eq:41}, this yields
\[
\sup_{I\subset\mathbb T} \frac{\mu_r(S(I))}{\omega(I)^{q/p} } \lesssim \epsilon ,\qquad r\ge r_0 .
\]
Since \(\epsilon>0\) is arbitrary, \eqref{eq:39} follows.

Now, we are going to prove Theorem~\ref{thm:1.2} (II). 

(i)\(\Rightarrow\)(ii) is immediate. 

(ii)\(\Rightarrow\)(iii).
Assume that \(I_d:H_\omega^p(\mathbb D)\to L^q(\mu)\) is bounded. For a nonnegative function \(g\in L_\omega^{p/q}(\mathbb T)\), let \(f=(M_\omega g)^{1/q}\) and consider its Herglotz transform
\[
\Gamma[f](z)=\int_{\mathbb T}\frac{\zeta+z}{\zeta-z}f(\zeta)\,dm(\zeta),\qquad z\in\mathbb D.
\]
Since \(\Gamma[f]=P[f+iHf]\), the boundedness of the Hilbert transform \(H\) on \(L_{\omega}^{p}(\mathbb{T})\) (see \cite{HMW73}), together with Lemma \ref{lem:2.11}, gives
\begin{equation}\label{eq:herglotz-norm}
\|\Gamma[f]\|_{H_\omega^p}^q
\lesssim\|f\|_{L_\omega^p}^q=\|M_\omega g\|_{L_\omega^{p/q}}
\lesssim\|g\|_{L_\omega^{p/q}}.
\end{equation}
For each \(z\in\mathbb D\), let \(E_z=\{\zeta\in\mathbb T:z\in\Gamma(\zeta)\}.\) Since \(E_z\) and \(I_z\) are concentric arcs with comparable lengths by \eqref{eq:4}, { Lemma \ref{lem:2.3}} yields
\begin{equation}\label{eq:44}
\omega(E_z)\asymp\omega(I_z).
\end{equation}
For \(\zeta\in E_z\), we have \(z\in\Gamma(\zeta)\), and hence
\[
P_z(\zeta)=\frac{1-|z|^2}{|\zeta-z|^2}\gtrsim\frac{1}{m(E_z)}.
\]
Since \(f\ge0\), it follows that
\begin{equation}\label{eq:45}
|\Gamma[f](z)|
\ge\operatorname{Re}\Gamma[f](z)=P[f](z)\ge\int_{E_z}f(\zeta)P_z(\zeta)\,dm(\zeta)\gtrsim
\inf_{\eta\in E_z}f(\eta).
\end{equation}
Thus, by Fubini's theorem, \eqref{eq:44}, \eqref{eq:45}, the boundedness of \(I_d\), and \eqref{eq:herglotz-norm},
\[
\begin{aligned}
\int_{\mathbb T}
\Phi_{\mu,\omega}(\zeta)g(\zeta)\omega(\zeta)\,dm(\zeta)
&=\int_{\mathbb D}\frac{1}{\omega(I_z)}\int_{E_z}g(\zeta)\omega(\zeta)\,dm(\zeta)\,d\mu(z)\\
&\lesssim\int_{\mathbb D}\inf_{\eta\in E_z}M_\omega g(\eta)\,d\mu(z)\\
&\lesssim\int_{\mathbb D}|\Gamma[f](z)|^q\,d\mu(z)\\
&\lesssim\|\Gamma[f]\|_{H_\omega^p(\mathbb D)}^q\\
&\lesssim\|g\|_{L_\omega^{p/q}(\mathbb T)}.
\end{aligned}
\]
Since \(p/q>1\), duality gives \(\Phi_{\mu,\omega}\in L_\omega^{p/(p-q)}(\mathbb T)\).

(iii)\(\Leftrightarrow\)(iv) follows from Lemma \ref{lem:4.7}.

(iii)\(\Rightarrow\)(i). It suffices to show that if \(\{f_n\}\) is a bounded sequence in \(H_{\omega}^{p}(\mathbb{D})\) such that \(f_n \to 0\) uniformly on compact subsets of \(\mathbb D\), then
\( \lim_{n\to\infty} \|f_n\|_{L^q(\mu)} = 0.\)
For \(0<r<1\), define the truncated measure \[d\mu_{r}(z)=\chi_{r\leq|z|<1}(z)d\mu(z).\]
Then \(0\leq \Phi_{\mu_r, \omega}(\zeta)\leq\Phi_{\mu, \omega}(\zeta)\) and \(\lim_{r\to 1} \Phi_{\mu_r, \omega}(\zeta)\rightarrow 0\) on \(\mathbb T\), a.e. Since \(\Phi_{\mu, \omega}\in L_{\omega}^{p/(p-q)}(\mathbb{T})\), by the dominated convergence theorem, for \(\epsilon>0\) we may choose \(r_\epsilon\in(0,1)\) such that
\[
\int_{\mathbb T}(\Phi_{\mu_{r_{\epsilon}},\omega}(\zeta))^{\frac{p}{p-q}}\,\omega(\zeta)dm(\zeta)<\epsilon^{\frac{p}{p-q}}.
\]
By the definition of \(Nf_n\), Fubini's theorem, \eqref{eq:44}, H\"older's inequality, and \eqref{eq:6},
\[
\begin{aligned}
\int_{\mathbb D\setminus\mathbb D(0,r_\epsilon)}|f_n(z)|^q\,d\mu(z)
&\le\int_{\mathbb T}Nf_n(\zeta)^q\left(    \int_{\mathbb D}    \frac{\chi_{E_z}(\zeta)}{\omega(E_z)}    \,d\mu_{r_\epsilon}(z)\right)\omega(\zeta)\,dm(\zeta)\\
&\lesssim\int_{\mathbb T}Nf_n(\zeta)^q\Phi_{\mu_{r_\epsilon},\omega}(\zeta)\omega(\zeta)\,dm(\zeta)\\
&\le\|Nf_n\|_{L_\omega^p(\mathbb T)}^q\|\Phi_{\mu_{r_\epsilon},\omega}\|_{L_\omega^{p/(p-q)}(\mathbb T)}\\
&\lesssim\epsilon\sup_n\|f_n\|_{H_\omega^p(\mathbb D)}^q.
\end{aligned}
\]
Since \(f_n\to0\) uniformly on compact subsets of \(\mathbb D\), for all sufficiently large \(n\),
\[
\begin{aligned}
\|f_n\|_{L^q(\mu)}^q
&=\int_{\mathbb D(0,r_\epsilon)}|f_n(z)|^q\,d\mu(z)+\int_{\mathbb D\setminus\mathbb D(0,r_\epsilon)}|f_n(z)|^q\,d\mu(z)\\
&\lesssim\epsilon^q\mu\bigl(\overline{\mathbb D(0,r_\epsilon)}\bigr)+\epsilon\sup_n\|f_n\|_{H_\omega^p(\mathbb D)}^q.
\end{aligned}
\]
Since \(\epsilon>0\) is arbitrary, it follows that \(\lim_{n\to\infty}\|f_n\|_{L^q(\mu)}=0\).

\vskip 8mm
	\section{The weighted Lipschitz spaces}
\vskip 8mm

The preceding embedding results also lead naturally to operator-theoretic applications. For \(g\in H(\mathbb{D})\), consider the Volterra-type integration operator
\[
(T_gf)(z)=\int_0^z f(\zeta)g'(\zeta)\,d\zeta,\quad z\in\mathbb{D}.
\]
Historically, this operator already appears in Pommerenke's work \cite{Po77}.
Recall that \(BMOA\) is the subspace of \(H^1\) consisting of analytic functions whose boundary values have bounded mean oscillation \cite{Ba80}.
Equivalently,  \(BMOA\) consists of all \(g\in H(\mathbb{D})\) such that
\[
\|g\|_{BMOA}^2=\sup_{I\subset \mathbb{T}}\frac{1}{|I|}\displaystyle\int_{S(I)}|g'(z)|^2(1-|z|^2)\,dA(z)<\infty.
\]
The boundedness and compactness properties of \(T_{g}\) have been investigated on classical Hardy spaces, Bergman spaces, Dirichlet-type spaces and so on \cite{AS95, AC01, AS97, Do07, Ra07, GP06}.

To study the Volterra-type integration operator $T_g: H_{\omega}^{p}(\mathbb{D})\rightarrow H_{\omega}^{q}(\mathbb{D})$ for $1<p, q<\infty$, we introduce the weighted Lipschitz spaces \(\Lambda^{\alpha}_{\omega}\) and the little weighted Lipschitz space \(\lambda^{\alpha}_{\omega}\).  For \(0<\alpha<\infty\) and a weight $\omega$, a function $f\in H(\mathbb{D})$ belongs to $\Lambda^{\alpha}_{\omega}$ if 
$$
\|f\|_{\Lambda^{\alpha}_{\omega}}=\sup_{z\in\mathbb{D}}\frac{(1-|z|)|f'(z)|}{\omega(I_z)^{\alpha}}<\infty.
$$
Moreover, a function $f\in\Lambda^{\alpha}_{\omega}$ belongs to $\lambda^{\alpha}_{\omega}$ if 
$$
\lim_{|z|\to1^-}\frac{(1-|z|)|f'(z)|}{\omega(I_z)^{\alpha}}=0.
$$
\begin{proposition}\label{pro:6.1}
Let \(1\le p<\infty\) and \(\omega \in A_p\). Then $\Lambda^{\alpha}_{\omega}$ contains only constants for \(\alpha>1\).
\end{proposition}

\begin{proof}
Let \(f\in\Lambda_\omega^\alpha\) and fix \(0<s<1\). Since the Hardy–Littlewood maximal operator is of weak type \((1,1)\), \(M\omega\in L^s(\mathbb T)\). Thus
\[
\begin{aligned}
\int_{\mathbb T}|f'(r\zeta)|^{s/\alpha}\,dm(\zeta)
&\lesssim (1-r)^{s(1-1/\alpha)}
\int_{\mathbb T}
\left(\frac{\omega(I_{r\zeta})}{m(I_{r\zeta})}\right)^s dm(\zeta)\\
&\le (1-r)^{s(1-1/\alpha)}
\int_{\mathbb T}(M\omega)^s\,dm
\longrightarrow0
\qquad(r\to1^-).
\end{aligned}
\]
Since the radial means of the subharmonic function \(|f'|^{s/\alpha}\) are nondecreasing, they must vanish identically. Hence \(f'\equiv0\), so \(f\) is constant.

\end{proof}

\begin{proposition}\label{pro:6.2}
Let \(0<\alpha<\infty, 1<p<\infty\) and \(\omega\in A_{p}\). Then the  space \(\lambda^{\alpha}_{\omega}\) is a closed  linear subspace of \(\Lambda^{\alpha}_{\omega}\) with respect to the seminorm \(\|\cdot\|_{\Lambda^{\alpha}_{\omega}}\).
\end{proposition}

\begin{proof}
Clearly, \(\lambda^\alpha_\omega\) is a linear subspace of \(\Lambda^\alpha_\omega\). Let \(g_n\in\lambda^\alpha_\omega\) and suppose that \(\|g_n-g\|_{\Lambda^\alpha_\omega}\to0\) for some \(g\in\Lambda^\alpha_\omega\). Given \(\varepsilon>0\), choose \(N\) such that
\(\|g-g_N\|_{\Lambda^\alpha_\omega}<\varepsilon/2\).
Since \(g_N\in\lambda^\alpha_\omega\), there exists \(r\in(0,1)\) such that, for \(r<|z|<1\),
\begin{align*}
\frac{(1-|z|)|g'(z)|}{\omega(I_z)^\alpha}&\le\|g-g_N\|_{\Lambda^\alpha_\omega}+\frac{(1-|z|)|g_N'(z)|}{\omega(I_z)^\alpha}\\
&<\frac{\varepsilon}{2}+\frac{\varepsilon}{2}=\varepsilon.
\end{align*}
Thus \(g\in\lambda^\alpha_\omega\), proving that \(\lambda^\alpha_\omega\) is closed in \(\Lambda^\alpha_\omega\).
\end{proof}

Next, we show that the closure of the polynomials in \((\Lambda^{\alpha}_{\omega},\|\cdot\|_{\Lambda^{\alpha}_{\omega}})\) is exactly \(\lambda^{\alpha}_{\omega}\).

\begin{proposition}\label{pro:6.3}
 Let \(1 < p < \infty\) and \(\omega \in A_p\). Suppose \(g \in \Lambda^{\alpha}_{\omega}, 0<\alpha<1/p.\) Then the following assertions are equivalent:
\begin{enumerate}
  \item[(i)] \(g \in \lambda^{\alpha}_{\omega}\);
  \item[(ii)] \(\lim_{r\to 1^-} \| g_r-g\|_{\Lambda^{\alpha}_{\omega}} = 0\);
  \item[(iii)] There is a sequence of polynomials \(\{P_n\}\) such that \(\lim_{n\to\infty} \|g - P_n\|_{\Lambda^{\alpha}_{\omega}} = 0\).
\end{enumerate}
\end{proposition}

\begin{proof}
\((iii)\Rightarrow(i)\). 
By \eqref{eq:36}, for every polynomial \(P\),
\[
\frac{(1-|z|)|P'(z)|}{\omega(I_z)^\alpha}
\lesssim (1-|z|)^{1-p\alpha}|P'(z)|
\longrightarrow0
\qquad (|z|\to1^-),
\]
since \(1-p\alpha>0\). Thus every polynomial belongs to \(\lambda_\omega^\alpha\), and { Proposition \ref{pro:6.2}} yields \(g\in\lambda_\omega^\alpha\).

\emph{\((i)\Rightarrow(ii)\).}
Let
\[
V(z) = (1 - |z|)\omega(I_z)^{-\alpha}.
\]
Since \(g'\) is uniformly continuous and \(V\) is bounded on compact subsets of \(\mathbb D\) , there exists \(r_{0}\in(0,1)\) such that, whenever \(r_{0}<r<1\),
\[
\sup_{|z| \le R} V(z)|g'(z) - rg'(rz)| <\frac{\epsilon}{2}.
\]
Assume \(g \in \lambda^{\alpha}_{\omega}\), for any \(\epsilon > 0\) there exists \(0<R<1\) such that
\[
\sup_{|z| > R}V(z)|g'(z)| < \frac{\epsilon}{4},
\qquad
\sup_{|z| > R} V(rz)|g'(rz)| <\frac{\epsilon}{4}.
\]
Since \(0 < \alpha < 1/p\) and \(m(I_z)\leq m(I_{rz})\), by { Lemma \ref{lem:2.3}}, we obtain
\begin{align*}
V(z)
&= (1 - |z|)\omega(I_z)^{-\alpha} \\
&\leq m(I_z)^{1-p\alpha} m(I_{rz})^{p\alpha}\omega(I_{rz})^{-\alpha} \\
&\leq  V(rz).
\end{align*}
Thus,  for \(r\) sufficiently close to \(1\),
\begin{align*}
\|g - g_r\|_{\Lambda^{\alpha}_{\omega}}
&= \sup_{z \in \mathbb D} V(z)|g'(z) - rg'(rz)| \\
&\leq\sup_{|z| > R} V(z)|g'(z) - rg'(rz)|+\sup_{|z| \leq R} V(z)|g'(z) - rg'(rz)| \\
&\lesssim\sup_{|z| > R} V(z)|g'(z)|+\sup_{|z| > R} V(rz)|g'(rz)|+\frac{\epsilon}{2} \\
&< \epsilon.
\end{align*}

\((ii)\Rightarrow(iii)\).
Fix \(\varepsilon>0\). By (ii), choose \(r\in(0,1)\) such that \(\|g-g_r\|_{\Lambda_\omega^\alpha}<\varepsilon/2\). Since \(g_r\) is analytic in \(\{|z|<1/r\}\), its Taylor polynomials \(P_n\) satisfy \(P_n'\to g_r'\) uniformly on \(\overline{\mathbb D}\). As \(V\) is bounded, for sufficiently large \(n\),
\[
\|g-P_n\|_{\Lambda_\omega^\alpha}
\le \|g-g_r\|_{\Lambda_\omega^\alpha}
+\sup_{z\in\mathbb D}V(z)\lvert g_r'(z)-P_n'(z)\rvert
<\varepsilon.
\]

\end{proof}

\begin{remark}
Fix \(1/p<\alpha\le1\), and define
\[
w(e^{i\theta})=|\theta|^{1/\alpha-1},
\qquad -\pi\le\theta<\pi.
\]
Since \(0\le1/\alpha-1<p-1\), we have \(w\in A_p\) (see, e.g., \cite[Example 7.1.7]{Gr14}). By symmetry and monotonicity, the integral of \(w\) over arcs of a fixed length is minimized by the arc centered at \(1\). Thus
\[
w(I)\ge\frac1{2\pi}\int_{-\pi m(I)}^{\pi m(I)}|\theta|^{1/\alpha-1}\,d\theta=\alpha\pi^{1/\alpha-1}m(I)^{1/\alpha}.
\]
For \(f(z)=z\), this gives
\[
\frac{(1-|z|)|f'(z)|}{w(I_z)^\alpha}\lesssim1,
\]
so \(f\in\Lambda_w^\alpha\). However, the arc \(I_r\) centered at \(1\) with \(m(I_r)=1-r\) satisfies
\[
\frac{(1-r)|f'(r)|}{w(I_r)^\alpha}\asymp1.
\]
Thus \(f\in\Lambda_w^\alpha\setminus\lambda_w^\alpha\). This counterexample shows that { Proposition \ref{pro:6.3}} fails in general for \(1/p<\alpha\le1\).
{ Proposition \ref{pro:6.1}} gives \(\Lambda_\omega^\alpha=\mathbb C\), so the conclusion holds trivially for \(\alpha>1\). { Proposition \ref{pro:6.3}} also holds at \(\alpha=1/p\).
Indeed, by Lemma~2.1(iii), we have \(\omega\in A_s\) for some \(1<s<p\). Applying Proposition~6.3 with \(s\) in place of \(p\) yields the conclusion at \(\alpha=1/p\), since \(1/p<1/s\).
\end{remark}



\vskip 8mm
\section{Applications of Theorem \ref{thm:1.2}}\label{sec:proofs-integration}
\vskip 8mm

Recall that the pseudo-hyperbolic metric \(\rho:\mathbb{D}\times\mathbb{D}\rightarrow[0,1)\) is defined by
\[
\rho(z, a) = \left| \frac{z - a}{1 - \overline{z}a} \right|.
\]
For each fixed \(0<r<1\), if \(\rho(z, a)<r\), then
\begin{equation}
(1 - |z|) \asymp 1 - |a| \asymp|1 -\overline{a}z|.
\label{eq:56}
\end{equation}
We will write
\[
\Delta(a, r):=\{z\in\mathbb{D}:\rho(z, a)<r\}
\]
for the pseudo-hyperbolic disk centered at \(a\) and radius \(r\).

\begin{lemma}\label{lem:5.9}
Let \( 1 < p < \infty \) and \( \omega \in A_p \). For a fixed \( r \in (0, 1) \), there exists a constant \( C > 0 \)  such that for all \( a, z \in \mathbb{D} \) with \( \rho(a, z) < r \),
\[
C^{-1}\omega(I_z) \leq \omega(I_a) \leq C\omega(I_z).
\]
\end{lemma}

\begin{proof}
Let \(W\) be the outer function with \(|W|=\omega\) almost everywhere on \(\mathbb{T}\), i.e.,
By { Theorem D}, we  have \(\log W\in \mathcal{B}\) and
\begin{equation}\label{eq:57}
|W(z)|(1-|z|)\asymp \omega(I_{z}), \quad z\in \mathbb{D}.
\end{equation}
Therefore
\begin{align*}
  \left|\log |W(a)| - \log |W(z)|\right| & =   \left| {\rm Re} (\log W(a)) - {\rm Re} (\log W(z))\right| \\
  & \leq    \left|\log W(a) - \log W(z) \right| \\
  & \leq    \|\log W\|_{\mathcal{B}}\frac{1}{2}\log\frac{1+\rho(z, a)}{1-\rho(z, a)}.
\end{align*}
Fixed \(0<r<1\).  Let \(C_{r}=\|\log W\|_{\mathcal{B}} \frac{1}{2}\lg\frac{1+r}{1-r}\). Then
\begin{equation}
e^{-C_{r}}\le\frac{|W(a)|}{|W(z)|}\le e^{C_{r}} , \quad \rho(z, a)<r.
\label{eq:58}
\end{equation}
Combining  \eqref{eq:56} ,\eqref{eq:57} and  \eqref{eq:58}   yields the result.
\end{proof}

Let \(\mathcal D(I)\) denote the dyadic decomposition of \(I\) and let \(\mathcal D_n(I)\) represent the set of  \(2^n\) arcs of length \(2^{-n}|I|\) obtained by \(n\) successive bipartition of \(I\) . 
For each \(J\in\mathcal D_{n}(I)\)  write  \(T(J)\) for the top half Carleson box of \(S(J),\) i.e.,
\[
T(J) = \{z \in S(J):  1-|z|\geq m(J)/2\}.
\]
Then 
\[
S(I)= \bigcup_{J \in \mathcal{D}(I)} T(J) =\bigcup_{n=0}^{\infty} \bigcup_{J \in \mathcal{D}_{n}(I)} T(J).
\]

\begin{lemma}\label{lem:5.10}
Let \( I \subset \mathbb{T} \) be an arc and let  \( T(I) \) be its associated top half Carleson box.
Then there exists an absolute constant \( 0 < r_0 < 1 \) independent of \( I \), such that
\[
\operatorname{diam}_\rho(T(I)) := \sup_{ a, z \in T(I)} \rho( a,z)\leq r_0.
\]
More precisely, one may take
\[
r_0 = \sqrt{\frac{323}{324}}.
\]
\end{lemma}

\begin{proof}
Take arbitrary points \(z = |z|e^{it}, a = |a|e^{is} \in T(I)\). By definition of \( T(I) \),
\[
|z|,|a|\in[1-m(I),1-m(I)/2),\quad|t - s| \leq 2\pi m(I).
\]
Hence
\[
1-|z|^2\geq1-|z|\ge \frac{m(I)}{2}, \qquad
1-|a|^2\geq1-|a|\ge \frac{m(I)}{2},
\]
and
\begin{align*}
 |1 - \bar{a}z| &=  \left|1 - |a||z|e^{i(t-s)}\right|\\
  &\leq  |1 - |a||z|| + |a||z| \left|1 - e^{i(t-s)}\right| \\
  &\leq  (1 - |z|) + (1 - |a|) + |t - s|\\
  &<  9m(I).
\end{align*}
Using the standard identity for the pseudohyperbolic, we obtain 
\[1-\rho^2(a,z)=\frac{(1-|z|^2)(1-|a|^2)}{|1-\bar a z|^2}> \frac{1}{324}.\] Since \(a,z\in T(I)\) were chosen arbitrarily, \[\operatorname{diam}_{\rho}(T(I))=\sup_{a,z\in T(I)}\rho(a,z)\leq \sqrt{\frac{323}{324}}.\]
\end{proof}

\begin{lemma}\label{lem:5.11}\label{lem:5.4}
Let \(1<p<\infty\), \(\omega\in A_p\), and \(s\ge1\). For a positive Borel measure \(\nu\) on \(\mathbb D\), define
\[
d\nu_{\omega,s}(z)
=\left(\frac{\omega(I_z)}{m(I_z)}\right)^s\,d\nu(z).
\]
Then \(\nu\) is an \(s\)-Carleson measure if and only if \(\nu_{\omega,s}\) is an \((\omega,s)\)-Carleson measure. Moreover,
\[
\|\nu_{\omega,s}\|_{\operatorname{Car}(\omega,s)}
\asymp \|\nu\|_{\operatorname{Car}(s)}.
\]
\end{lemma}

\begin{proof}
Suppose first that \(s=1\) and \(\nu\) is a Carleson measure. Fix an arc \(I\), and choose a fixed enlargement \(J\) such that
\[
E_z:=\{\zeta\in\mathbb T:z\in\Gamma(\zeta)\}\subset J,
\qquad z\in S(I).
\]
Let
\[
f(z)=\frac{\omega(E_z)}{m(E_z)}\chi_{S(I)}(z).
\]
Since \(\zeta\in E_z\subset J\) whenever \(z\in\Gamma(\zeta)\cap S(I)\), we have \(Nf\le M(\omega\chi_J)\chi_J\). By geometric comparability, the Carleson embedding estimate,
\[
\begin{aligned}
\nu_{\omega,1}(S(I))
&=\int_{S(I)}\frac{\omega(I_z)}{m(I_z)}\,d\nu(z)\\
&\lesssim \int_{\mathbb D}f\,d\nu\\
&\lesssim \|\nu\|_{\operatorname{Car}(1)}
\int_{\mathbb T}Nf\,dm\\
&\le \|\nu\|_{\operatorname{Car}(1)}\int_J M(\omega\chi_J)\,dm\\
&\lesssim \|\nu\|_{\operatorname{Car}(1)}\,\omega(J),
\end{aligned}
\]
where the last step also uses the  \(A_\infty\) property and the doubling property of \(\omega\).
Conversely, assume that \(\nu_{\omega,1}\) is an \(\omega\)-Carleson measure. Write \(\omega'=\omega^{-1/(p-1)}\), and let
\[
g(z)=\left(\frac{\omega'(E_z)}{m(E_z)}\right)^{p-1}\chi_{S(I)}(z).
\]
The same  argument as above gives \(Ng\le\bigl(M(\omega'\chi_J)\bigr)^{p-1}\chi_J\). By geometric comparability, H\"older’s inequality and the weighted Carleson embedding estimate,
\[
\begin{aligned}
\nu(S(I))
&=\int_{S(I)}\frac{m(I_z)}{\omega(I_z)}\,d\nu_{\omega,1}(z)\\
&\lesssim \int_{\mathbb D}g\,d\nu_{\omega,1}\\
&\lesssim \|\nu_{\omega,1}\|_{\operatorname{Car}(\omega,1)}
\int_{\mathbb T}Ng\,\omega\,dm\\
&\le \|\nu_{\omega,1}\|_{\operatorname{Car}(\omega,1)}
\int_J\bigl(M(\omega'\chi_J)\bigr)^{p-1}\omega\,dm\\
&\lesssim \|\nu_{\omega,1}\|_{\operatorname{Car}(\omega,1)}\,m(I),
\end{aligned}
\]
where the last estimate follows from H\"older’s inequality, the boundedness of \(M\) on \(L^p(\omega)\), and the \(A_p\) condition. Taking suprema over \(I\) proves the assertion for \(s=1\).

Suppose now that \(s>1\) and \(\nu\) is an \(s\)-Carleson measure. Together with { Lemma \ref{lem:5.9}}  and { Lemma \ref{lem:5.10}}, we have the estimate
\begin{equation}\label{eq:59}
\omega(I_z)\asymp \omega(J), \qquad z\in T(J).
\end{equation} 
Since \(\omega\in A_p\), there exists \(\delta>0\) such that
\(\omega(J)\lesssim 2^{-n\delta}\omega(I)\) for \(J\in\mathcal D_n(I)\). Hence
\[
\begin{aligned}
\nu_{\omega,s}(S(I))
&=\sum_{J\in\mathcal D(I)}
\int_{T(J)}
\left(\frac{\omega(I_z)}{m(I_z)}\right)^s\,d\nu(z)\\
&\lesssim
\sum_{J\in\mathcal D(I)}
\left(\frac{\omega(J)}{m(J)}\right)^s\nu(S(J))\\
&\le \|\nu\|_{\operatorname{Car}(s)}
\sum_{n=0}^{\infty}
\left(\max_{J\in\mathcal D_n(I)}\omega(J)\right)^{s-1}
\sum_{J\in\mathcal D_n(I)}\omega(J)\\
&\lesssim \|\nu\|_{\operatorname{Car}(s)}
\,\omega(I)^s\sum_{n=0}^{\infty}2^{-n\delta(s-1)}\\
&\lesssim \|\nu\|_{\operatorname{Car}(s)}\,\omega(I)^s.
\end{aligned}
\]
Conversely, assume that \(\nu_{\omega,s}\) is an \((\omega,s)\)-Carleson measure. Since \(s>1\),
\[
\begin{aligned}
\nu(S(I))
&=\sum_{J\in\mathcal D(I)}
\int_{T(J)}
\left(\frac{m(I_z)}{\omega(I_z)}\right)^s
\,d\nu_{\omega,s}(z)\\
&\lesssim
\sum_{J\in\mathcal D(I)}
\left(\frac{m(J)}{\omega(J)}\right)^s
\nu_{\omega,s}(S(J))\\
&\le
\|\nu_{\omega,s}\|_{\operatorname{Car}(\omega,s)}
\sum_{n=0}^{\infty}\sum_{J\in\mathcal D_n(I)}m(J)^s\\
&=
\|\nu_{\omega,s}\|_{\operatorname{Car}(\omega,s)}
\,m(I)^s\sum_{n=0}^{\infty}2^{-n(s-1)}\\
&\lesssim
\|\nu_{\omega,s}\|_{\operatorname{Car}(\omega,s)}
\,m(I)^s.
\end{aligned}
\]
Taking the supremum over \(I\) completes the proof.
\end{proof}

The following lemma is the weighted Carleson measure version of the classical characterizations of  \(BMOA\) and \(VMOA\).
\begin{lemma}\label{lem:5.5}
Let \(1 < p < \infty\), \(\omega \in A_p\). Let \(g \in H(\mathbb{D})\), define
\[
d\mu_g^{\omega}(z) = |g'(z)|^2 \omega(I_{z}) \, dA(z).
\]
Then the following hold:
\begin{enumerate}
  \item \(g \in BMOA\) if and only if \(\mu_g^\omega\) is an \(\omega\)-Carleson measure, i.e.,
  \[
  \sup_{I \subset \mathbb{T}} \frac{\mu_g^\omega(S(I))}{\omega(I)} < \infty.
  \]
  \item \(g \in VMOA\) if and only if \(\mu_g^\omega\) is a vanishing \(\omega\)-Carleson measure, i.e.,
  \[
  \lim_{|I| \to 0} \frac{\mu_g^\omega(S(I))}{\omega(I)} = 0.
  \]
\end{enumerate}
Moreover,  one has
\[
\|g\|_{BMOA} \asymp \sup_{\|f\|_{H_{\omega}^{p}(\mathbb{D})} = 1} \left( \int_{\mathbb{D}} |f(z)|^p \, d\mu_g^\omega(z) \right)^{1/2}.
\]
\end{lemma}

\begin{proof}
By Lemma \ref{lem:5.4} and Theorem \ref{thm:1.2} (I),
\[
\|g\|^{2}_{BMOA}=\|\mu_g\|_{\mathrm{Car}}\asymp\|\mu^{\omega}_g\|_{\mathrm{Car}(\omega)}\asymp\sup_{\|f\|_{H_{\omega}^{p}(\mathbb{D})} = 1}\int_{\mathbb{D}} |f(z)|^p \, d\mu_g^\omega(z).
\]
Applying Lemma \ref{lem:5.4} to the restrictions of the two measures to \(\{|z|>r\}\) and letting \(r\to1^{-}\), then (2) follows from the classical Carleson measure characterization of \(VMOA\).
\end{proof}

\subsection{\texorpdfstring{The case \(1<p<\infty\)}{The case 1 < p < infinity}}

\begin{theorem}\label{thm:5.6}
Let \(1<p<\infty,~\omega\in A_{p}\) and \(g\in H(\mathbb{D}).\) Then  \(T_{g}: H_{\omega}^{p}(\mathbb{D})\rightarrow H_{\omega}^{p}(\mathbb{D})\) is bounded if and only if \(g\in BMOA\). Moreover, if \(g(0)=0\), we have
\[
\|T_{g}\|_{H_{\omega}^{p}(\mathbb{D})\rightarrow H_{\omega}^{p}(\mathbb{D})}\asymp\|g\|_{BMOA}.
\]
\end{theorem}

\begin{proof}
Suppose that \( g \in BMOA \). Take \( f \in H^\infty (\mathbb{D})\). From \((T_{g}f)^{\prime}=fg^{\prime}\), we get
 \[
 d\mu_{T_{g}f}(z)=|(T_g f)'(z)|^2(1-|z|^2)\,dA(z) \leq \|f\|^{2}_{H^{\infty}(\mathbb{D})} d\mu_{g}(z).
 \]
 Since \(g\in BMOA\), the measure \(\mu_g\) is a Carleson measure. Therefore \(\mu_{T_g f}\) is also a Carleson measure. This implies
  \[
  T_{g}f\in BMOA\subset H_{\omega}^{p}(\mathbb{D}).
  \]
For \(p\geq2\), we use the weighted Hardy--Stein estimate \eqref{eq:13}, H\"older's inequality, and { Lemma \ref{lem:5.5}} to get
\begin{align*}
 \|T_gf\|_{H_{\omega}^{p}(\mathbb{D})}^p  &\asymp  \int_{\mathbb D} |T_gf(z)|^{p-2}|(T_gf)^{\prime}(z)|^2\omega(I_{z})dA(z)\\
 &=\int_{\mathbb D} |T_gf(z)|^{p-2}|f(z)|^2d\mu^{\omega}_{g}(z)\\
  &\leq \left(\int_{\mathbb D} |T_gf(z)|^p d\mu^{\omega}_{g}(z)\right)^{\frac{p-2}{p}}\left(\int_{\mathbb D} |f(z)|^pd\mu^{\omega}_{g}(z)\right)^{\frac{2}{p}}\\
  &\lesssim \|g\|^{2(p-2)/p}_{BMOA}\|T_gf\|_{H_{\omega}^{p}(\mathbb{D})}^{p-2}\|g\|^{4/p}_{BMOA}\|f\|_{H_{\omega}^{p}(\mathbb{D})}^2.
\end{align*}
Thus,  \[\|T_{g}f\|_{H_{\omega}^{p}(\mathbb{D})}\leq C\|g\|_{BMOA}\|f\|_{H_{\omega}^{p}(\mathbb{D})}.\] 
By Fubini's theorem and \eqref{eq:4}, we have
\begin{equation}\label{eq:51}
\int_{\mathbb D}|f(z)|^pd\mu^{\omega}_g(z)\asymp \int_{\mathbb T}\int_{\Gamma(\zeta)}|f(z)|^p |g'(z)|^2|  dA(z)\omega(\zeta)dm(\zeta)
\end{equation}
For  \(1<p<2\). We write
\[
|f(z)|^{2}=|f(z)|^{2-p}|f(z)|^{p}.
\]
We use the weighted Fefferman--Stein estimate \eqref{eq:12} and H\"older's inequality.
Together with the \(L^p\)-boundedness of \(N\), \eqref{eq:51}, and { Lemma \ref{lem:5.5}}, this gives
\begin{align*}
\|T_gf\|_{H_{\omega}^{p}(\mathbb{D})}^p &\asymp 
\int_{\mathbb T}\left(\int_{\Gamma(\zeta)}|f(z)|^2 |g'(z)|^2 \,dA(z)\right)^{p/2}\omega(\zeta)dm(\zeta)\\
&\le \int_{\mathbb T}(N(f)(\zeta))^{\frac{p(2-p)}{2}}\left(\int_{\Gamma(\zeta)}|f(z)|^p |g'(z)|^2 \,dA(z)\right)^{p/2}\omega(\zeta)dm(\zeta)\\
&\le \|N(f)\|_{L_\omega^p(\mathbb{T})}^{\frac{p(2-p)}{2}}\left(\int_{\mathbb T}\int_{\Gamma(\zeta)}|f(z)|^p |g'(z)|^2 dA(z)\omega(\zeta)dm(\zeta)\right)^{p/2}\\
&\lesssim \|f\|_{H_{\omega}^{p}(\mathbb{D})}^{\frac{p(2-p)}{2}}\left(\int_{\mathbb D}|f(z)|^pd\mu^{\omega}_g(z)\right)^{p/2}\\
&\lesssim  \|f\|_{H_{\omega}^{p}(\mathbb{D})}^{\frac{p(2-p)}{2}}\left(\|g\|^{2}_{BMOA}\|f\|_{H_{\omega}^{p}(\mathbb{D})}^p\right)^{p/2}. 
\end{align*}
Thus,  
\begin{equation}\label{eq:51.1}
\|T_{g}f\|_{H_{\omega}^{p}(\mathbb{D})}\leq C\|g\|_{BMOA}\|f\|_{H_{\omega}^{p}(\mathbb{D})}.
\end{equation}
We now extend this estimate to \(H_\omega^p(\mathbb D)\). Since \(H^\infty\) is dense in \(H_\omega^p(\mathbb D)\), for any \(f\in H_\omega^p(\mathbb D)\)  choose \(f_n\in H^\infty\) such that\(f_n\to f\) in \(H_\omega^p(\mathbb D)\). By { Lemma \ref{lem:4.2}}, \(f_n\to f\) locally uniformly in \(\mathbb D\), and hence \(T_gf_n(z)\to T_gf(z)\) for every \(z\in\mathbb D\). Fatou’s lemma and the estimate \eqref{eq:51.1} give
\[
\|T_gf\|_{H_\omega^p(\mathbb D)}
\le \liminf_{n\to\infty}\|T_gf_n\|_{H_\omega^p(\mathbb D)}
\le C\|g\|_{BMOA}\|f\|_{H_\omega^p(\mathbb D)}.
\]
Thus 
\[
\|T_g\|_{H_\omega^p(\mathbb D)\to H_\omega^p(\mathbb D)}\le C\|g\|_{BMOA}.
\]

Suppose that \(T_g\) is bounded on \(H_{\omega}^{p}(\mathbb{D})\). Consider first the case \(p\geq2\). We write
\[
|f(z)|^{p}=|f(z)|^{p-2}|f(z)|^{2}
\]
From \eqref{eq:51}, H\"older's inequality, the \(L^{p}\)-boundedness of \(N\) and the weighted Fefferman--Stein estimate \eqref{eq:13} we obtain
\begin{equation} \label{eq:52}
\begin{aligned}
 \int_{\mathbb{D}}|f(z)|^{p}d\mu^{\omega}_{g}(z) &\asymp   \int_{\mathbb{T}} \int_{\Gamma(\zeta)} |f(z)|^p |g'(z)|^2 \, dA(z)\omega(\zeta) dm(\zeta) \\
  &\leq  \int_{\mathbb{T}}(N(f)(\zeta))^{p-2} \int_{\Gamma(\zeta)} |f(z)|^2 |g'(z)|^2 \, dA(z)\omega(\zeta) dm(\zeta) \\
 &\leq   \|N(f)\|^{p-2}_{L_\omega^{p}(\mathbb{T})}\left(\int_{\mathbb{T}} \left( \int_{\Gamma(\zeta)} |(T_g f)'|^2 \, dA \right)^{p/2}\omega(\zeta) dm(\zeta) \right)^{2/p}  \\
 &\lesssim  \|f\|_{H_{\omega}^{p}(\mathbb{D})}^{p-2}  \|T_{g}f\|_{H_{\omega}^{p}(\mathbb{D})}^2 
\end{aligned}
\end{equation}
Taking supremum over \(\|f\|_{H_{\omega}^{p}(\mathbb{D})}=1\) and  { Lemma \ref{lem:5.5}} give
\[
\|g\|_{BMOA}\leq C\|T_{g}\|_{H_{\omega}^{p}(\mathbb{D})\to H_{\omega}^{p}(\mathbb{D})}.
\]

Finally,  assume that \(1<p<2\).
For \(0<r<1\), define
\[
d\mu_{g,r}^\omega(z)=\chi_{r\mathbb{D}}(z)\,d\mu_g^\omega(z)=\chi_{r\mathbb{D}}(z)|g'(z)|^2 \omega(I_{z}) \, dA(z).\]
If \(m(I)<1-r\), then \(S(I)\cap\{|z|<r\}=\emptyset\), and hence
\(\mu_{g,r}^{\omega}(S(I))=0\). If \(m(I)\ge 1-r\), then
\(\mu_{g,r}^{\omega}(S(I))\le \mu_{g,r}^{\omega}(\mathbb D)<\infty,\)
while by \eqref{eq:36} we have \(\omega(I)\ge m(I)^p\ge (1-r)^p.\)
It follows that
\[
\sup_I\frac{\mu_{g,r}^{\omega}(S(I))}{\omega(I)}<\infty.
\]
Thus \(\mu_{g,r}^{\omega}\) is an \(\omega\)-Carleson measure, and by Theorem \ref{thm:1.2} (I),
\[
\sup_{\|f\|_{H_{\omega}^{p}(\mathbb{D})}=1}\int_{\mathbb D}|f(z)|^p\,d\mu_{g,r}^{\omega}(z)\asymp\|\mu_{g,r}^{\omega}\|_{\mathrm{Car}(\omega)}.
\]
For \(f\in H_{\omega}^{p}(\mathbb{D})\), we write
\[
|f(z)|^{p}=|T_{g}f|^{\frac{p(2-p)}{2}}|T_{g}f|^{\frac{p(p-2)}{2}}|f|^{p}.
\]
Applying  H\"older's inequality and the weighted Hardy--Stein estimate  \eqref{eq:12} , we obtain
\begin{equation}
\begin{aligned}
\int_{\mathbb{D}}|f(z)|^p\,d\mu_{g,r}^\omega(z)
&\le \left(\int_{\mathbb{D}}|T_gf(z)|^p\,d\mu_{g,r}^\omega(z)\right)^{1-\frac p2}\left(\int_{\mathbb{D}}|T_gf(z)|^{p-2}|f(z)|^2\,d\mu_{g,r}^\omega(z)\right)^{\frac p2}  \\
&\lesssim \left(\|\mu_{g,r}^\omega\|_{\mathrm{Car}(\omega)}\|T_gf\|_{H_{\omega}^{p}(\mathbb{D})}^p\right)^{1-\frac p2}\left(\|T_gf\|_{H_{\omega}^{p}(\mathbb{D})}^p\right)^{\frac p2}  \\
&= \|\mu_{g,r}^\omega\|_{\mathrm{Car}(\omega)}^{1-\frac p2}\|T_gf\|_{H_{\omega}^{p}(\mathbb{D})}^p.
\label{eq:53}
\end{aligned}
\end{equation}
Taking the supremum over all \(f\in H_{\omega}^{p}(\mathbb{D})\) with
\(\|f\|_{H_{\omega}^{p}(\mathbb{D})}=1\), we obtain
\begin{equation}\label{eq:54}
\|\mu_{g,r}^{\omega}\|_{\mathrm{Car}(\omega)}\lesssim\|T_g\|_{H_{\omega}^{p}(\mathbb{D})\to H_{\omega}^{p}(\mathbb{D})}^2,\qquad 0<r<1.
\end{equation}
Substituting the estimate \eqref{eq:54} into \eqref{eq:53} and letting \(r\to1^{-}\), the monotone convergence theorem yields
\begin{equation}\label{eq:55}
\int_{\mathbb{D}}|f(z)|^p\,d\mu_{g}^\omega(z)=\lim_{r\to1^-}\int_{\mathbb{D}}|f(z)|^p\,d\mu_{g,r}^\omega(z)\lesssim\|T_g\|_{H_{\omega}^{p}(\mathbb{D})\to H_{\omega}^{p}(\mathbb{D})}^{2-p}\|T_{g}f\|_{H_{\omega}^{p}(\mathbb{D})}^p .
\end{equation}
By { Lemma \ref{lem:5.5}}, this implies \(g\in \operatorname{BMOA} .\)
Moreover,  one has
\[
\|g\|_{\operatorname{BMOA}}^2\asymp\sup_{\|f\|_{H_{\omega}^{p}(\mathbb{D})}=1}\int_{\mathbb{D}}|f(z)|^p\,d\mu_g^\omega(z)\lesssim\|T_g\|_{H_{\omega}^{p}(\mathbb{D})\to H_{\omega}^{p}(\mathbb{D})}^2.
\]
\end{proof}

To  describe the compactness of the  operator \( T_g : H_{\omega}^{p}(\mathbb{D}) \to H_\omega^q(\mathbb{D}) \),  we need first the following   Lemma.

\begin{lemma}\label{lem:5.7}
Let \(1 < p, q < \infty\) and let \(\omega \in A_{\min\{p,q\}}\). Then the  operator \(T_{P_n} \) is compact from \(H_{\omega}^{p}(\mathbb{D})\) to \(H_\omega^q(\mathbb{D})\) for any holomorphic polynomial \(P_n\).
\end{lemma}

\begin{proof}
Let \(\{f_k\} \subset H_{\omega}^{p}(\mathbb{D})\) be a bounded sequence that converges uniformly to zero on compact subsets of the unit disk \(\mathbb{D}\), and fix \(0<\epsilon <1\).
Take \(0<r<1\) with \(1-r<\epsilon\) and then there exists \(k_0\) such that \(\sup_{|z| \le r} |f_k(z)| < \epsilon\) for all \(k \ge k_0\).
Using the weighted Fefferman--Stein estimate \eqref{eq:7} and splitting \(\mathbb{D}\) into  a compact part \(|z|\leq r\) and a tail \(|z|>r\) , we obtain
\begin{align*}
  \|T_{P_n} f_k\|_{H_\omega^q(\mathbb{D})}^q  &\asymp   \int_{\mathbb{T}} \left(\int_{\Gamma(\zeta)} |P_n'(z)|^{2}| f_k(z)|^2\,dA(z)\right)^{q/2}\omega(\zeta) dm(\zeta)\\
   &\lesssim  \epsilon^q \|P_n\|_{H_\omega^q(\mathbb{D})}^q + \|P_n'\|_{H^{\infty}(\mathbb{D})}^q \, I_\omega(f_k)
\end{align*}
with
\[
I_\omega(f_k) = \int_{\mathbb{T}} \left( \int_{\Gamma(\zeta) \cap \{|z| > r\}} |f_k(z)|^2 dA(z) \right)^{q/2} \omega(\zeta)dm(\zeta).
\]
If \(q \le p\), by H\"older's inequality,
\begin{align*}
 I_\omega(f_k) &\leq  \int_{\mathbb{T}} (N(f_{k})(\zeta))^{q} \left( \int_{\Gamma(\zeta) \cap \{|z| > r\}} \, dA(z) \right)^{q/2}\omega(\zeta) dm(\zeta) \\
 &\leq  \left( \int_{ |z| > r} \, dA(z) \right)^{q/2} \|N(f_{k})\|_{L^{q}(\omega)}^{q}  \\
  &\lesssim  (1-r)^{q/2} \|f_k\|_{H_\omega^q(\mathbb{D})}^q \\
  &\lesssim  (1-r)^{q/2} \|f_k\|_{H_{\omega}^{p}(\mathbb{D})}^q \\ 
  &\leq  C\epsilon^{q/2}.
\end{align*}
If \(p < q\), write \(|f_k|^2 = |f_k|^{2-2p/q}  |f_k|^{2p/q}.\)
Using the pointwise estimate \eqref{eq:25}, the first factor is bounded by \[|f_k(z)|^{2-2p/q}\lesssim \|f_k\|_{H_{\omega}^{p}(\mathbb{D})}^{2-2p/q} \omega(I_z)^{2/q-2/p}.\] Substituting this estimate into \(I_\omega(f_k)\)  gives
\begin{align*}
I_\omega(f_k) &\lesssim  \|f_k\|_{H_{\omega}^{p}(\mathbb{D})}^{q-p} \int_{\mathbb{T}} (N(f_{k})(\zeta)))^{p} \left( \int_{\Gamma(\zeta) \cap \{|z| > r\}} \omega(I_z)^{2/q-2/p} \, dA(z) \right)^{q/2}\omega(\zeta) dm(\zeta)\\
&\leq  \sup_{\zeta\in\mathbb{T}}\left(\int_{\Gamma(\zeta)\cap\{|z|>r\}}(1-|z|)^{2p/q-2}\,dA(z)\right)^{q/2}  \|f_k\|_{H_{\omega}^{p}(\mathbb{D})}^{q-p}\|N(f_{k})\|_{L_\omega^{p}(\mathbb{T})}^{p}\\
&\leq  \sup_{\zeta\in\mathbb{T}}\left(\int^{1}_{r}\int_{\{\theta:\rho e^{i\theta}\in\Gamma(\zeta)\}}(1-\rho)^{2p/q-2}\,d\theta d\rho\right)^{q/2}  \|f_k\|_{H_{\omega}^{p}(\mathbb{D})}^{q}\\
&\leq \left(\int_r^1 (1-\rho)^{2p/q-2}(1-\rho)\,d\rho \right)^{q/2} \|f_k\|_{H_{\omega}^{p}(\mathbb{D})}^{q}\\
&\lesssim (1-r)^{p}\|f_k\|_{H_{\omega}^{p}(\mathbb{D})}^{q}\\
&\leq  C \epsilon^{p}
\end{align*}
Since \(\epsilon > 0\) is arbitrary, \(\|T_{P_n} f_k\|_{H_\omega^q(\mathbb{D})} \to 0\). Hence \(T_{P_n}\) is compact.
\end{proof}

Recall that the space of holomorphic functions of vanishing mean oscillation, \( VMOA \), is the closure of the holomorphic polynomials in \( BMOA \).
Now we are ready to prove the result on the compactness of \( T_g : H^p \to H^p \). 
\begin{theorem}
Let \(1<p<\infty\) and \(\omega\in A_{p}\). Then \(T_{g}: H_{\omega}^{p}(\mathbb{D})\rightarrow H_{\omega}^{p}(\mathbb{D})\) is compact if and only if \(g\in VMOA\).
\end{theorem}
\begin{proof}
If \(g\in VMOA\), then there exists a sequence of polynomials \(P_n\) such that
\[
\|g-P_n\|_{BMOA}\to0.
\]
Applying { Theorem~\ref{thm:5.6}}, 
\[
\|T_g-T_{P_n}\|_{H_{\omega}^{p}(\mathbb{D})\to H_{\omega}^{p}(\mathbb{D})}=\|T_{g-P_n}\|_{H_{\omega}^{p}(\mathbb{D})\to H_{\omega}^{p}(\mathbb{D})}
\lesssim \|g-P_n\|_{BMOA}\to0.
\]
By Lemma \ref{lem:5.7}, each \(T_{P_n}\) is compact on \(H_{\omega}^{p}(\mathbb{D})\).
Therefore, \(T_g\) is compact as the operator-norm limit of compact operators.

Conversely, assume  \(T_g\) is compact on \(H_{\omega}^{p}(\mathbb{D}).\)
Let \(\{f_k\}\) be a bounded sequence in \(H_{\omega}^{p}(\mathbb{D})\) such that \(f_k\to0\)
uniformly on compact subsets of \(\mathbb D\).
Using the estimates \eqref{eq:52} and  \eqref{eq:55} already established in the proof of { Theorem~\ref{thm:5.6}}, we obtain the following: 
if \(p\ge2,\) then
\[
\int_{\mathbb D}|f_k(z)|^p\,d\mu_g^\omega(z)
\lesssim
\|f_k\|_{H_{\omega}^{p}(\mathbb{D})}^{p-2}
\|T_g f_k\|_{H_{\omega}^{p}(\mathbb{D})}^2
\to0
\]
and if \(1<p<2,\)
\[
\int_{\mathbb{D}} |f_k(z)|^p \, d\mu_g^\omega(z) \lesssim \|T_g\|_{H_{\omega}^{p}(\mathbb{D}) \to H_{\omega}^{p}(\mathbb{D})}^{2-p} \|T_g f_k\|_{H_{\omega}^{p}(\mathbb{D})}^p \to 0.
\]
Therefore, the embedding \(I_d:H_{\omega}^{p}(\mathbb{D})\to L^p(\mu_g^\omega)\)
is compact. By Theorem~\ref{thm:1.2} (I), this is equivalent to
\[
\lim_{|I|\to0}\frac{\mu_g^\omega(S(I))}{\omega(I)}=0.
\]
Finally, Lemma~\ref{lem:5.5} implies that \(g\in VMOA\).
\end{proof}

\vskip 8mm
\subsection{\texorpdfstring{The case \(1<p<q<\infty\)}{The case 1 < p < q < infinity}}
\vskip 8mm

\begin{lemma}\label{lem:5.12}
Let \(s>1\), \(1<p<\infty, ~\omega\in A_p\). For \(f\in H(\mathbb D)\), define
\[
d\mu_f^\omega(z) =|f'(z)|^2\omega(I_z)\,dA(z).
\]
Then \(\mu_f^\omega\) is an \((\omega,s)\)-Carleson measure if and only if \(f\in \Lambda^{\frac{s-1}{2}}_{\,\omega\,}.\)
Moreover,
\[
\|\mu_f^\omega\|_{\operatorname{Car}(\omega,s)}\asymp\|f\|_{\Lambda^{\frac{s-1}{2}}_{\,\omega\,}}^2 .
\]
\end{lemma}

\begin{proof}
Define the auxiliary measure
\(d\nu_f(z)=|f'(z)|^2\frac{m(I_z)^s}{\omega(I_z)^{s-1}}\,dA(z).\)
Then
\begin{align*}
d(\nu_f)_{\omega,s}(z)&=\left(\frac{\omega(I_z)}{m(I_z)}\right)^s d\nu_f(z)\\
&=\left(\frac{\omega(I_z)}{m(I_z)}\right)^s|f'(z)|^2\frac{m(I_z)^s}{\omega(I_z)^{s-1}}\,dA(z)\\
&=d\mu_f^\omega(z).
\end{align*}
By { Lemma \ref{lem:5.11}},  it remains to prove  \(\nu_f\) is a \(s\)-Carleson measure.
Assume first that
\(f\in \Lambda^{\frac{s-1}{2}}_{\,\omega\,}.\)
By definition,
\[
|f'(z)|\le\|f\|_{\Lambda^{\frac{s-1}{2}}_{\,\omega\,}}\,\frac{\omega(I_z)^{\frac{s-1}{2}}}{1-|z|},\qquad z\in\mathbb D.
\]
Since \(s>1\), for every arc \(I\subset\mathbb T\),
\begin{align*}
\nu_f(S(I))&\lesssim\|f\|_{\Lambda^{\frac{s-1}{2}}_{\,\omega\,}}^2\,\int_{S(I)}(1-|z|)^{s-2}\,dA(z)\\
&\asymp\|f\|_{\Lambda^{\frac{s-1}{2}}_{\,\omega\,}}^2\, m(I)\int_0^{m(I)}t^{s-2}\,dt\\
&\asymp\|f\|_{\Lambda^{\frac{s-1}{2}}_{\,\omega\,}}^2\, m(I)^s.
\end{align*}
 Thus
\[
\|\mu^{\omega}_{f}\|_{\mathrm{Car}(\omega,s)}\asymp\|\nu_f\|_{\mathrm{Car}(s)}\lesssim\|f\|_{\Lambda^{\frac{s-1}{2}}_{\,\omega\,}}^2.
\]

Conversely, assume that\(\|\mu^{\omega}_{f}\|_{\mathrm{Car}(\omega,s)}<\infty.\)
Fix \(a\in\mathbb D\), and  assume without loss of generality that \(|a|>1/2\).  Set \(a^{\star}=\frac{3|a|-1}{2}e^{iarg a}\) so that \(D(a,\frac{1}{2}(1-|a|))\subset S(I_{a^{\star}}).\)
Since \(|f'|^2\) is subharmonic, the mean value inequality yields
\[
|f'(a)|^2\lesssim\frac{1}{(1-|a|)^2}\int_{D(a,\frac{1}{2}(1-|a|))}|f'(z)|^2\,dA(z).
\]
Since \(D(a,\frac{1-|a|}{2}) \subset \Delta(a,\frac{1}{2})\),
by { Lemma \ref{lem:5.9}} and { Lemma \ref{lem:2.3}}  we obtain
\begin{align*}
|f'(a)|^2 &\lesssim \frac{1}{(1 - |a|)^2 \omega(I_a)} \int_{D(a, \frac{1 - |a|}{2})} |f'(z)|^2 \omega(I_z) \, dA(z) \\
&\lesssim \frac{\mu_f^\omega(S(I_{a^{\star}}))}{(1 - |a|)^2 \omega(I_a)} \\
&\lesssim\|\mu_f^\omega\|_{\operatorname{Car}(\omega, s)} \frac{\omega(I_a)^{s-1}}{(1 - |a|)^2},
\end{align*}
and it follows that
\[
\|f\|^{2}_{\Lambda^{\frac{s-1}{2}}_{\,\omega\,}}\leq C\|\mu^{\omega}_{f}\|_{\mathrm{Car}(\omega,s)}.
\]
\end{proof}



\begin{theorem}\label{thm:5.14}
 Let \(1<p<q<\infty\) and  \(\omega\in A_p\). Then  \( T_g:H_{\omega}^{p}(\mathbb{D})\to H_\omega^q(\mathbb{D})\) is bounded if and only if \(g\in\Lambda_{\frac{1}{p}-\frac{1}{q}}(\omega)\). 
\end{theorem}
\begin{proof}
Assume that \(T_g :H_{\omega}^{p}(\mathbb{D})\to H_\omega^q(\mathbb{D})\) is bounded. For any \(a\in\mathbb{D}\), define the test function
\[
f_{a,p}(z)=\frac{(1-|a|)^N}{(1-\overline az)^N\,\omega(I_a)^{1/p}}.
\]
Then
\(\sup_{a\in\D}\|f_{a,p}\|_{H_{\omega}^{p}(\mathbb{D})}<\infty\), and so \(T_g(f_{a,p})\in H_\omega^q(\mathbb{D})\).
For \(z\in\mathbb D\), by Cauchy's integral formula and { Lemma \ref{lem:4.2}},
\begin{equation}\label{eq:60}
|f_{a,p}(z)g'(z)|\lesssim\frac{2}{1-|z|}\sup_{|\xi-z|=(1-|z|)/2}|T_g(f_{a,p})(\xi)|
\lesssim\frac{\|T_g(f_{a,p})\|_{H_\omega^q(\mathbb{D})}}{(1-|z|)(\omega(I_z))^{1/q}}.
\end{equation}
Evaluating the  estimate at \(z=a\) gives
\[
\frac{(1-|a|)|g'(a)|}{\omega(I_a)^{\frac{1}{p}-\frac{1}{q}}}\lesssim\|T_g\|_{H_{\omega}^{p}(\mathbb{D})\rightarrow H_\omega^q(\mathbb{D})}.
\]
Hence, \(g\in\Lambda_{\frac{1}{p}-\frac{1}{q}}(\omega)\). 

Conversely, suppose \( g \in \Lambda_{\frac{1}{p}-\frac{1}{q}}(\omega) \). Let \(\gamma=2(\frac{1}{p}-\frac{1}{q})+1\).
Consider the case \( 1 < q \leq 2 \). 
We write
\[
|f(z)|^{2}=|f(z)|^{2-p\gamma}|f(z)|^{p\gamma}.
\]
By the weighted Fefferman--Stein estimate \eqref{eq:7}, H\"older's inequality, \eqref{eq:51}, { Lemma \ref{lem:5.12}}, and Theorem \ref{thm:1.2} (I), we obtain
\begin{align*}
\|T_g f\|_{H_\omega^q(\mathbb{D})}^q 
&\asymp \int_{\mathbb{T}} \left( \int_{\Gamma(\zeta)}  |f(z)|^2 |g'(z)|^2 dA(z) \right)^{q/2}\omega(\zeta) dm(\zeta) \\
&\leq\int_{\mathbb{T}}(N(f)(\zeta))^{\frac{q(2-p\gamma)}{2}}\left( \int_{\Gamma(\zeta)}  |f(z)|^{p\gamma} |g'(z)|^2 dA(z) \right)^{q/2}\omega(\zeta) dm(\zeta)\\
&\leq \|N(f)\|_{L_\omega^p(\mathbb{T})}^{q(2-p\gamma)/2} \left( \int_{\mathbb{D}} |f(z)|^{p\gamma} d\mu_g^\omega(z) \right)^{q/2} \\
&\leq \|f\|_{H_{\omega}^{p}(\mathbb{D})}^{q(2-p\gamma)/2}\left( \|\mu_g^\omega\|_{\operatorname{Car}(\omega, \gamma)} \|f\|_{H_{\omega}^{p}(\mathbb{D})}^{p\gamma} \right)^{q/2} \\
&\leq \|g\|_{\Lambda^{\frac1p-\frac1q}_{\,\omega\,}}^{q} \|f\|_{H_{\omega}^{p}(\mathbb{D})}^q.
\end{align*} 

Consider the case \(q>2\). Define \(r=q\gamma /(q-2),\) \(r'=p\gamma/2\). By the weighted Hardy-Stein estimate \eqref{eq:13}, H\"older's inequality,  Theorem \ref{thm:1.2} (I) and { Lemma \ref{lem:5.12}}, we obtain
\begin{align*}
\|T_gf\|_{H_\omega^q(\mathbb{D})}^q &\asymp  \int_{\mathbb D}|T_gf(z)|^{q-2}|f(z)|^2|g'(z)|^2\omega(I_{z})dA(z)\\
  & \le  \left(\int_{\mathbb D}|T_gf(z)|^{q\gamma}\,d\mu^{\omega}_g(z)\right)^{1/r}\left(\int_{\mathbb D}|f(z)|^{p\gamma}\,d\mu^{\omega}_g(z)\right)^{1/r'}\\
  &\lesssim \left(\|\mu^{\omega}_{g}\|_{\mathrm{Car}(\omega,\gamma)}\|T_gf\|_{H_\omega^q(\mathbb{D})}^{q\gamma}\right)^{1/r} \left(\|\mu^{\omega}_{g}\|_{\mathrm{Car}(\omega,\gamma)}\|f\|^{p\gamma}_{H_{\omega}^{p}(\mathbb{D})}\right)^{^{1/r^{\prime}}}\\
   &\lesssim \|g\|_{\Lambda^{\frac1p-\frac1q}_{\,\omega\,}}^{q}\|T_gf\|^{q-2}\|f\|_{H_{\omega}^{p}(\mathbb{D})}^2.
\end{align*}
This proves that \(T_g:H_{\omega}^{p}(\mathbb{D})\to H_\omega^q(\mathbb{D})\) is bounded.
\end{proof}

\begin{theorem}
Let \(1<p<q<\infty\) and \(\omega\in A_p\). Then 
\(T_g:H_{\omega}^{p}(\mathbb{D})\to H_\omega^q(\mathbb{D})\) is compact if and only if \(g\in \lambda^{\frac{1}{p}-\frac{1}{q}}_{\,\omega\,}\).
\end{theorem}

\begin{proof}

Assume \(g\in \lambda^{\frac{1}{p}-\frac{1}{q}}_{\,\omega\,}\). By { Proposition\ref{pro:6.3}},  there exist polynomials \(P_n\) such that
\[
\lim_{n\rightarrow\infty}\|g - P_n\|_{ \Lambda^{\frac{1}{p}-\frac{1}{q}}_{\,\omega\,}}=0.
\]
Using the estimate from { Theorem~\ref{thm:5.14}}, we obtain
\[
\|T_g-T_{P_n}\|_{H_{\omega}^{p}(\mathbb{D})\to H_\omega^q(\mathbb{D})}=\|T_{g-P_n}\|_{H_{\omega}^{p}(\mathbb{D})\to H_\omega^q(\mathbb{D})}
\lesssim \|g-P_n\|_{\Lambda^{\frac{1}{p}-\frac{1}{q}}_{\,\omega\,}}\to0.
\]
By { Lemma \ref{lem:5.7}}, each \(T_{P_n}\) is compact from \(H_{\omega}^{p}(\mathbb{D})\) to \(H_\omega^q(\mathbb{D})\). Therefore, \(T_g\) is compact as the operator-norm limit of compact operators.

Conversely, suppose \(T_g : H_{\omega}^{p}(\mathbb{D}) \to H_\omega^q(\mathbb{D})\) is compact. Let \(\{a_k\} \subset \mathbb{D}\) be a sequence such that \(|a_k| \to 1^-\). For each \(k\), define the test function
\[
f_k(z) = \frac{(1 - |a_k|)^N}{(1 - \bar{a}_k z)^N \, \omega(I_{a_k})^{1/p}},
\]
where \(N\) is a sufficiently large integer. Then \(\{f_k\}\) is bounded in \(H_{\omega}^{p}(\mathbb{D})\) and converges to zero uniformly on compact subsets of \(\mathbb{D}\). By the compactness of \(T_g\),
we have \(\|T_g f_k\|_{H_\omega^q(\mathbb{D})} \to 0\). Using the estimate in the proof of { Theorem~\ref{thm:5.14}}, we have 
\[
|f_k(z) g'(z)| \lesssim \frac{\|T_g f_k\|_{H_\omega^q(\mathbb{D})}}{(1 - |z|) \, \omega(I_z)^{1/q}}, \qquad z \in \mathbb{D}.
\]
Evaluating at \(z = a_k\) and using the definition of \(f_k\), we obtain
\[
\frac{(1 - |a_k|)  |g'(a_k)|}{(\omega(I_{a_k}))^{\frac{1}{p} - \frac{1}{q}} }   
\lesssim \|T_g f_k\|_{H_\omega^q(\mathbb{D})} \to 0.
\]
Hence \(g \in \lambda^{\frac{1}{p}-\frac{1}{q}}_{\,\omega\,}\).

\end{proof}

\subsection{\texorpdfstring{The case \(1<q<p<\infty\)}{The case 1 < q < p < infinity}}

We first recall the characterization of generalized area operators.
Let \(\mu\) be a positive Borel measure on \(\mathbb D\) and let \(s>0\).
For \(f\in H(\mathbb{D})\), define
\[
A_\mu^s(f)(\zeta)=\left(\int_{\Gamma(\zeta)}|f(z)|^s\frac{d\mu(z)}{1-|z|}\right)^{1/s},\qquad \zeta\in\mathbb T.
\]
Concerning the description of the boundedness of \( A^{s}_{\mu} : H^p(\mathbb{B}_n) \to L^q(\mathbb{S}_n) \) when \( 0 < q < p < \infty \), in one dimension several cases were solved in \cite{GLW10}.  
It was proved that, when \( q > s \), and \( 0 < q < p < \infty \), then \( A^{s}_{\mu} : H^p(\mathbb{B}_1) \to L^q(\mathbb{S}_1) \) is bounded if and only if the function \( \tilde{\mu} \) belongs to \( L^{r/s}(\mathbb{S}_1) \), where  
\[
\tilde{\mu}(\zeta) = \int_{\Gamma(\zeta)} \frac{d\mu(z)}{(1 - |z|^2)^n}, \quad \zeta \in \mathbb{S}_n.
\]
they also conjecture that the description obtained holds also for all possible values of \( p, q, s \). Recentlly,  this conjecture was proofed in all dimensions by \cite{LP24}.  
In what follows, we shall connect the boundedness of \(T_g\) with the boundedness of a generalized area operator.
\begin{lemma}
\label{lem:5.20}
Let \( 0 < q < p < \infty \) and \( s > 0 \). Let \( \mu \) be a positive Borel measure on \( \mathbb{B}_n \). Then the operator \( A_{\mu,s} : H^p(\mathbb{B}_n) \to L^q(\mathbb{S}_n) \) is bounded if and only if \( \tilde{\mu} \in L^{r/s}(\mathbb{S}_n) \) with \( r = pq/(p-q) \). Moreover, one has  
\[
\|A_{\mu,s}\|_{H^p \to L^q(\mathbb{S}_n)} \asymp \|\tilde{\mu}\|_{L^{r/s}(\mathbb{S}_n)}^{1/s}.
\]
\end{lemma}

\begin{theorem}
Let \(1<q<p<\infty\) and \(\omega\in A_q\).   Then the following conditions are equivalent:
  \begin{enumerate}
    \item[(a)] The operator \(T_g:H_{\omega}^{p}(\mathbb{D})\rightarrow H_\omega^q(\mathbb{D})\) is compact;
    \item[(b)] The operator \(T_g:H_{\omega}^{p}(\mathbb{D})\rightarrow H_\omega^q(\mathbb{D})\) is bounded;
    \item[(c)] \(g\in H_{\omega}^{r}(\mathbb{D})\), where \(r=pq/(p-q).\)
  \end{enumerate}
Moreover, if \(g(0)=0\), then
  \[
  \|g\|_{H_{\omega}^{r}(\mathbb{D})}\asymp
  \|T_g\|_{H_{\omega}^{p}(\mathbb{D})\rightarrow H_\omega^q(\mathbb{D})}.
  \]
\end{theorem}

\begin{proof}

We first prove the equivalence \((b)\Rightarrow(c)\). Let \(W\) denote the outer function whose boundary modulus satisfies \(W=\omega\) a.e. on \(\mathbb{T}\). Define the measure
\[
d\mu_g^{W^{2/r}}(z)=|g'(z)|^2|W(z)|^{2/r}(1-|z|)\,dA(z).
\]
For \(f\in H_{\omega}^{p}(\mathbb{D})\), set \(F=W^{1/p}f\). Then \(\|f\|_{H_{\omega}^{p}(\mathbb{D})}\asymp \|F\|_{H^{p}(\mathbb{D})}\). By the weighted Fefferman--Stein estimate,
\begin{align*}
\|T_g f\|_{H_\omega^q(\mathbb{D})}^q
&\asymp\int_{\mathbb T}\left(\int_{\Gamma(\zeta)}|W(z)|^{2/q}|f(z)|^2|g'(z)|^2\,dA(z)\right)^{q/2}dm(\zeta) \\
&=\int_{\mathbb T}\left(\int_{\Gamma(\zeta)}|F(z)|^2\frac{d\mu_g^{W^{2/r}}(z)}{1-|z|}\right)^{q/2}dm(\zeta) \\
&=\|A_{\mu_g^{W^{2/r}}}^{2}F\|_{L^q(\mathbb T)}^q.
\end{align*}
Assume now that \(T_g:H_{\omega}^{p}(\mathbb{D})\to H_\omega^q(\mathbb{D})\) is bounded. 
For an arbitrary \(F\in H^p(\mathbb D)\), put \(f=W^{-1/p}F\). Then
\(f\in H_{\omega}^{p}(\mathbb{D})\) and \(\|f\|_{H_{\omega}^{p}(\mathbb{D})} \asymp\|F\|_{H^p(\mathbb D)}.\)
By the preceding identity and the boundedness of \(T_g\), we have
\begin{align*}
\|A_{\mu_g^{W^{2/r}}}^{2}F\|_{L^q(\mathbb T)}^q
&\asymp\|T_g f\|_{H_\omega^q(\mathbb{D})}^q  \\
&\le\|T_g\|_{H_{\omega}^{p}(\mathbb{D})\to H_\omega^q(\mathbb{D})}^q\|f\|_{H_{\omega}^{p}(\mathbb{D})}^q  \\
&\lesssim\|T_g\|_{H_{\omega}^{p}(\mathbb{D})\to H_\omega^q(\mathbb{D})}^q\|F\|_{H^p(\mathbb D)}^q .
\end{align*}
Hence \(A_{\mu_g^{W^{2/r}}}^{2}:H^p(\mathbb D)\to L^q(\mathbb T)\)
is bounded and
\[
\|A_{\mu_g^{W^{2/r}}}^{2}\|_{H^p(\mathbb D)\to L^q(\mathbb T)} \lesssim \|T_g\|_{H_{\omega}^{p}(\mathbb{D})\to H_\omega^q(\mathbb{D})} .
\]
Using { Lemma \ref{lem:5.20}} in one dimensional case with \(s = 2\) and \(r=pq/(p-q)\)  , it follows that  the operator  \( A^{2}_{\mu^{W^{2/r}}_{g}} : H^p \to L^q \) is bounded if and only if 
\(\widetilde{\mu}^{W^{2/r}}_g(\zeta)  \in L^{r/2}.\) Moreover, one has
\[
\|  A_{\mu_g^{W^{2/r}}}^{2} \|_{H^p(\mathbb{D}) \to L^q(\mathbb{T})}\asymp \| \widetilde{\mu}_g^{W^{2/r}} \|^{1/2}_{L^{r/2}(\mathbb{T})}.
\]
 Using the weighted Fefferman--Stein estimate  again, we obtain
\begin{align*}
\|g-g(0)\|_{H_{\omega}^{r}(\mathbb{D})}^r&\asymp\int_{\mathbb T}\left(\int_{\Gamma(\zeta)}|W(z)|^{2/r}|g'(z)|^2\,dA(z)\right)^{r/2}dm(\zeta) \\
&=\int_{\mathbb T}\left(\int_{\Gamma(\zeta)} \frac{d\mu^{W^{2/r}}_g(z)}{1 - |z|}\right)^{r/2}dm(\zeta) \\&=\|\widetilde{\mu}_g^{W^{2/r}}\|_{L^{r/2}(\mathbb{T})}^{r/2}.
\end{align*}
Therefore
\[
\|g-g(0)\|_{H_{\omega}^{r}(\mathbb{D})}\asymp \|\widetilde{\mu}_g^{W^{2/r}}\|^{1/2}_{L^{r/2}(\mathbb{T})}\asymp\| A_{\mu_g^{W^{2/r}}}^{2} \|_{H^p(\mathbb{D}) \to L^q(\mathbb{T})}\asymp \|T_{g}\|_{H_{\omega}^{p}(\mathbb{D})\rightarrow H_\omega^q(\mathbb{D})}.
\]

The implication \((a) \Rightarrow (b) \) is immediate. It only remains to prove that \((c) \Rightarrow (a) \). Since polynomials are dense in \(H_{\omega}^{r}(\mathbb{D})\), there exist
 a sequence of polynomials \(P_{n}\)  such that
  \[
  \lim_{n\rightarrow\infty}\|g-P_{n}\|_{H_{\omega}^{r}(\mathbb{D})}=0.
  \]
  Then, by the norm equivalence established above,
\[
\|T_g-T_{P_n}\|_{H_{\omega}^{p}(\mathbb{D})\to H_\omega^q(\mathbb{D})}=\|T_{g-P_n}\|_{H_{\omega}^{p}(\mathbb{D})\to H_\omega^q(\mathbb{D})}
\lesssim \|g-P_n\|_{H_{\omega}^{r}(\mathbb{D})}\to0
\]
By { Lemma \ref{lem:5.7}}, each \(T_{P_n}\) is compact from \(H_{\omega}^{p}(\mathbb{D})\) to \(H_{\omega}^{q}(\mathbb{D})\).
Thus, \(T_g\) is compact as the operator-norm limit of compact operators.
\end{proof}



\vskip 5mm	
{\bf Data availability} There are no data associated with this manuscript.


{\bf Conflict of interest}  On behalf of all authors, the corresponding author states that there is no conflict of
interest.

\end{document}